\documentclass[11pt]{amsart}

\usepackage{graphicx}
\usepackage{tikz}
\definecolor{ovalink}{RGB}{46,46,51}
\definecolor{sideblue}{RGB}{31,77,120}
\definecolor{gapred}{RGB}{186,36,36}
\definecolor{markgreen}{RGB}{22,117,73}
\usepackage{amsaddr}
\usepackage{amssymb}
\usepackage{amsthm}
\usepackage{subcaption}
\usepackage{upgreek}
\usepackage{xcolor}
\usepackage[T1]{fontenc}
\usepackage{lmodern}
\usepackage{microtype}
\usepackage{amsmath,mathrsfs}
\usepackage{enumitem}
\usepackage{placeins}
\usepackage{cite}

\usepackage[mathlines]{lineno}

\usepackage[hidelinks]{hyperref}
\hypersetup{
  pdftitle={Preserving Sets, their Singularities and the Isoperimetric Deficit of Ovals},
  pdfauthor={Maksymilian Filip Safarewicz and Michal Zwierzynski},
  pdfsubject={Complex and real (r,k)-Fourier components, Preserving Branches, and Preserving Sets},
  pdfkeywords={hedgehog, Preserving Branch, Fourier projection, isoperimetric deficit, cusp, oriented area}
}

\usepackage{pict2e}
\definecolor{HalmosRed}{RGB}{176,41,41}
\newsavebox{\astroidbox}
\ExplSyntaxOn
\AtBeginDocument{
  \sbox{\astroidbox}{
    \color{HalmosRed}
    \setlength{\unitlength}{.45em}
    \begin{picture}(0,0)
      \moveto(1,0)
      \int_step_inline:nnnn {3}{3}{360} {
        \lineto(\fp_eval:n{cosd(#1)^3},\fp_eval:n{sind(#1)^3})
      }
      \fillpath
    \end{picture}
  }
}
\ExplSyntaxOff
\newcounter{halmosangle}
\newcommand{\halmosstep}{15} % Degrees per use. The astroid has period 90 degrees.
\makeatletter
\renewcommand{\qedsymbol}{%
  \begingroup
    \setlength{\fboxsep}{.08em}%
    \setlength{\fboxrule}{.035em}%
    \fbox{\makebox[.9em][c]{%
      \raisebox{.32em}[.77em][.13em]{%
        \rotatebox{\thehalmosangle}{\usebox{\astroidbox}}}}}%
  \endgroup
  \ifmeasuring@\else\ifh@\else
    \addtocounter{halmosangle}{\halmosstep}%
    \ifnum\value{halmosangle}>89
      \addtocounter{halmosangle}{-90}%
    \fi
  \fi\fi}
\makeatother

\numberwithin{equation}{section}

\newtheorem{theorem}{Theorem}[section]
\newtheorem{proposition}[theorem]{Proposition}
\newtheorem{corollary}[theorem]{Corollary}
\newtheorem{lemma}[theorem]{Lemma}

\theoremstyle{definition}
\newtheorem{definition}[theorem]{Definition}
\newtheorem{example}[theorem]{Example}
\theoremstyle{remark}
\newtheorem{remark}[theorem]{Remark}

\newcommand{\R}{\mathbb{R}}
\newcommand{\C}{\mathbb{C}}
\newcommand{\Z}{\mathbb{Z}}

\newcommand{\cA}{\mathcal{A}}

\newcommand{\cH}{\mathcal{H}}

\newcommand{\cO}{\mathcal{O}}
\newcommand{\cP}{\mathcal{P}}
\newcommand{\cR}{\mathcal{R}}
\newcommand{\cZ}{\mathcal{Z}}
\newcommand{\dd}{\,\mathrm{d}}
\newcommand{\e}{\mathrm{e}}
\newcommand{\ii}{\mathrm{i}}
\newcommand{\ind}{\mathbf{1}}
\newcommand{\doi}[1]{\href{https://doi.org/#1}{doi:#1}}

\title[Preserving Sets, their Singularities and the~Isoperimetric Deficit of~Ovals]{Preserving Sets, their Singularities and the~Isoperimetric Deficit of~Ovals}

\author[M.F. Safarewicz and M. Zwierzy\'nski]{Maksymilian Filip Safarewicz$^{1,\star}$, Michał Zwierzy\'nski$^{2}$}
\address{Warsaw University of Technology\\
Faculty of Mathematics and Information Science\\
ul. Koszykowa 75,
00-662 Warszawa,
Poland}
\email{\scriptsize $^{1}$Maksymilian.Safarewicz.dokt@pw.edu.pl, ORCID:\,0009-0001-5049-1093}
\email{\scriptsize $^{2}$Michal.Zwierzynski@pw.edu.pl, ORCID:\,0000-0002-9627-1563}

\makeatletter
\renewcommand{\@setemails}{%
  \raggedright
  \settowidth{\hangindent}{\hspace{\normalparindent}\textit{E-mail}\enspace}%
  \textit{E-mail}\enspace{\ttfamily\emails}.}
\makeatother

\thanks{$^{\star}$Corresponding author}



\begin{document}

\begin{abstract}
%\internallinenumbers 
%%%XXX tez wazne dla linii dla recenzji
Let~$\cO$ be a~smooth oval with support function~$h$, perimeter $L_{\cO}$, and area $A_{\cO}$. For each integer $k\geqslant2$, we decompose its isoperimetric deficit as
\begin{equation*}
\Delta_{\cO}:=L_{\cO}^2-4\uppi A_{\cO}
=4\uppi\sum_{[r]\in\mathfrak R_k}
\left|A_{\cP_{[r],k}(\cO)}\right|.
\end{equation*}
Here $[r]=\{r,-r\}$ runs through the~sign orbits modulo~$k$, and $A_{\cP_{[r],k}}$ denotes oriented area. The~support function of~the~$(r,k)$-Preserving Set $\cP_{[r],k}$ consists of~the~harmonics of~$h$ of~orders $n\geqslant2$ with $n\equiv\pm r\pmod k$. Each partial sum gives a~lower bound for~$\Delta_{\cO}$. We characterize equality and prove a~sharp $L^2$ estimate for the~remainder.

For~$2\leqslant r\leqslant k/2$, we recover $\cP_{[r],k}$ from the~side lengths of~circumscribed equiangular $k$-gons. We prove sharp bounds for the~oriented area of~their vertex centroid curve and their mean isoperimetric deficit. This~construction extends to~planar hedgehogs. For~$r\not\equiv-r\pmod k$, the~Preserving Set is the~pointwise sum of~two Preserving Branches obtained by~rotating and averaging contact points. Generically, both branches are immersions and the~only singularities of~their sum are ordinary cusps.
\end{abstract}

\maketitle

\vspace*{-1.6em}
{\small\tableofcontents}

%%%XXX dodawanie liinii dla recenzji
%\linenumbers

\section{Introduction}\label{sec:introduction}

\noindent
Let~$\cO$ be an~oval with support function~$h$, and fix an~integer $k\geqslant2$. In~\cite{SafarewiczZwier2026} we studied the~average of~$h$ over~$k$ equally spaced normal directions,
\begin{equation*}
\frac{1}{k}\sum_{j=0}^{k-1}h\left(s+\frac{2\uppi j}{k}\right).
\end{equation*}
Subtracting the~mean $a_0$ of~$h$ gives the~support function of~the~$k$th Order Preserving Set. This operation retains precisely the~nonconstant harmonics of~order divisible by~$k$. For~$k>2$, we proved that $4\uppi$ times the~absolute value of~its oriented area is a~lower bound for the~isoperimetric deficit $\Delta_{\cO}=L_{\cO}^2-4\uppi A_{\cO}$, where $L_{\cO}$ and~$A_{\cO}$ denote the~perimeter and enclosed area of~$\cO$, respectively.

The~average above equals $w_k(s)/k$, where $w_k$ is the~generalized width introduced by~Ou and Pan~\cite{OuPan2010} in~their extension of~Chernoff's area--width inequality~\cite{Chernoff1969}. In~particular, the~$k$th Order Preserving Set has support function $w_k/k-a_0$ and reduces to~a~point precisely when $w_k$ is constant. We now express the~difference between the~two sides of~our earlier inequality in~terms of~the~other discrete Fourier coefficients of~these $k$ values of~$h$.

Fix~a remainder $r\in\Z_k$. The~complex $(r,k)$-Fourier component of~$h$ is the~function
\begin{equation*}
(E_{r,k}h)(s)=\frac{1}{k}\sum_{j=0}^{k-1}\e^{-2\uppi\ii rj/k}
h\left(s+\frac{2\uppi j}{k}\right).
\end{equation*}
Note that it retains precisely the~frequencies $n\equiv r\pmod k$. For real~$h$, the~functions $E_{r,k}h$ and~$E_{-r,k}h$ are complex conjugates. Summing $E_{t,k}h$ over~$t\in\{r,-r\}$ gives the~real $(r,k)$-Fourier component $\Pi_{[r],k}h$. After removing the~constant and first harmonics, we obtain the~support function of~the~$(r,k)$-Preserving Set $\cP_{[r],k}$. Theorem~\ref{thm:ordinary-master} shows that the~disk with the~same perimeter as~$\cO$ exceeds $\cO$ in~area by~exactly the~sum of~the~absolute oriented areas of~these hedgehogs.

Each complex Fourier component has a~geometric interpretation. To~obtain the~$(r,k)$-Preserving Branch $Z_{r,k}$, we rotate the~$j$th normalized contact point through $-2\uppi(r+1)j/k$ and average the~resulting points. The~extra rotation through $-2\uppi j/k$ aligns the~normal directions. When $r\not\equiv-r\pmod k$, two immersed branches can have a~pointwise sum with cusps. For example, two circles of~radii $2$ and~$1$ give a~three-cusped curve in~Figure~\ref{fig:ordinary-pairing-k4}. For fixed~$k$, there is an~open dense set of~support functions for which all non-self-conjugate branches are immersions and the~only singularities of~the~Preserving Sets are ordinary cusps (see~Theorem~\ref{thm:generic-singularities}).

Meissner~\cite[Sections~IV--VI and~VIII]{Meissner1909} characterized ovals whose circumscribed equiangular $k$-gons have constant perimeter, have a~common vertex centroid, or are all regular. The~first two properties correspond to~the~vanishing of~$\cP_{[0],k}$ and~$\cP_{[1],k}$, respectively. Regularity requires all the~remaining Preserving Sets to~vanish. We distinguish them by~keeping the~successive side lengths and changing the~turning angle to~$2\uppi r/k$. The~displacement of~the~resulting chain recovers $p_{[r],k}$ for~$2\leqslant r\leqslant\lfloor k/2\rfloor$ (see~Theorem~\ref{thm:polygon-closure}). We also sharpen the~inequality for the~$k$th Order Midpoint Set from~\cite{SafarewiczZwier2026} and bound the~mean isoperimetric deficit of~the~circumscribed polygons (see~Theorems~\ref{thm:centroid-sharp} and~\ref{thm:mean-poly}).

The~use of~Fourier series in~the~isoperimetric problem goes back to~Hurwitz~\cite{Hurwitz1902}. Cuf\'{\i}, Gallego, and Revent\'os~\cite{CufiGallegoReventos2018} sharpened his upper bound for the~deficit in~terms of~the~oriented area of~the~evolute. Kwong and Lee~\cite{KwongLee2021} obtained sharp bounds from higher order Wirtinger inequalities. Kwong~\cite{Kwong2024} treated both smooth curves and polygons. Identities involving the~areas of~the~Wigner caustic and related curves were obtained for ovals and rosettes in~\cite{Zwierzynski2016,Zwierzynski2020,Zwierzynski2025,Zwierzynski2026}. We recover the~identity for ovals when~$k=2$ and give a~sharp stability estimate for every partial sum in~Theorem~\ref{thm:ordinary-stability}.

\medskip
\noindent\textit{Support functions and oriented area.}\label{sec:preliminaries}
For background on~support functions and Fourier series in~convex geometry, see~\cite{Groemer1996,Schneider2014}. Write
\begin{equation*}
u(s)=(\cos(s),\sin(s)),\qquad v(s)=u'(s)=(-\sin(s),\cos(s)).
\end{equation*}
For a~smooth real $2\uppi$-periodic function~$f$, the~envelope of~the~lines $\langle x,u(s)\rangle=f(s)$ is the~planar hedgehog
\begin{equation}\label{eq:Gamma-f}
\cH_f(s)=f(s)u(s)+f'(s)v(s).
\end{equation}
We use $\cH_f$ for both the~parameterized curve and its image, retaining the~parameter whenever we add curves or compute areas. For the~geometry of~hedgehogs and multihedgehogs, see~\cite{ArnoldEtAl2017,MartinezMaure2006,Rochera2023}. Differentiating \eqref{eq:Gamma-f} gives
\begin{equation}\label{eq:radius}
\cH_f'(s)=\rho_f(s)v(s),\qquad \rho_f=f+f''.
\end{equation}
Thus the~zeros of~the~signed radius of~curvature $\rho_f$ are precisely the~singular parameters. Throughout, an~\emph{oval} is a~smooth closed strictly convex plane curve with positive curvature, parameterized by~its outer normal angle.

Mixed area extends to~hedgehogs~\cite{MartinezMaure2006}. For smooth real periodic functions $f$ and~$g$, its bilinear form is
\begin{equation}\label{eq:mixed-area-form}
\cA(f,g)=\frac12\int_0^{2\uppi}\bigl(fg-f'g'\bigr)\dd s.
\end{equation}
In~particular, Green's formula and integration by~parts give the~oriented area, counted with winding number,
\begin{equation*}
A_{\cH_f}
=\frac12\int_0^{2\uppi}\det\bigl(\cH_f(s),\cH_f'(s)\bigr)\dd s
=\frac12\int_0^{2\uppi}f\rho_f\dd s=\cA(f,f).
\end{equation*}

Let~$\cH=\cH_h$ have support function
\begin{equation}\label{eq:ordinary-Fourier}
h(s)=a_0+\sum_{n=1}^{\infty}
\bigl(a_n\cos(ns)+b_n\sin(ns)\bigr).
\end{equation}
Its Steiner point and mean width are as follows:
\begin{equation*}
S(\cH)=(a_1,b_1),
\qquad \overline w=2a_0=\frac{1}{\uppi}\int_0^{2\uppi}h(s)\dd s.
\end{equation*}
We normalize $h$ by~putting
\begin{equation}\label{eq:ordinary-normalization}
\widehat h(s)=h(s)-a_0-a_1\cos(s)-b_1\sin(s).
\end{equation}
By~linearity of~\eqref{eq:Gamma-f},
\begin{equation}\label{eq:ordinary-normalized-curve}
\cH_{\widehat h}(s)=\cH_h(s)-S(\cH)-\frac{\overline w}{2}u(s).
\end{equation}
Translations and addition of~a~constant to~$h$ leave $\widehat h$ unchanged. Parseval's identity gives
\begin{align}
A_{\cH_h}
&=\uppi a_0^2-\frac{\uppi}{2}\sum_{n=2}^{\infty}
(n^2-1)(a_n^2+b_n^2),\label{eq:ordinary-area}\\
A_{\cH_{\widehat h}}
&=-\frac{\uppi}{2}\sum_{n=2}^{\infty}
(n^2-1)(a_n^2+b_n^2).\label{eq:normalized-area}
\end{align}
For an~oval $\cO=\cH_h$, we have $L_{\cO}=2\uppi a_0$. Its isoperimetric deficit is therefore
\begin{equation}\label{eq:isoperimetric-deficit}
\Delta_{\cO}:=L_{\cO}^2-4\uppi A_{\cO}
=2\uppi^2\sum_{n=2}^{\infty}(n^2-1)(a_n^2+b_n^2)
=-4\uppi A_{\cH_{\widehat h}}.
\end{equation}

\section{Fourier components, Preserving Branches, and Preserving Sets}\label{sec:ordinary-rk}

\noindent
Identify $\R^2$ with~$\C$ and write $R_\alpha$ for rotation through~$\alpha$ about the~origin. Fix an~integer $k\geqslant2$ and define the~cyclic shift on~smooth complex-valued $2\uppi$-periodic functions by
\begin{equation*}
T_k f=f\left(\cdot+\frac{2\uppi}{k}\right).
\end{equation*}
Its spectral projectors are
\begin{equation}\label{eq:complex-projector-ordinary}
E_{r,k}f:=\frac{1}{k}\sum_{j=0}^{k-1}\e^{-2\uppi\ii rj/k}T_k^jf,
\qquad r\in\Z_k.
\end{equation}
We call $E_{r,k}f$ the~\emph{complex $(r,k)$-Fourier component} of~$f$. For real~$f$, these components satisfy
\begin{equation*}
\overline{E_{r,k}f}=E_{-r,k}f.
\end{equation*}

To~associate a~planar curve with a~smooth complex-valued function~$q$, set
\begin{equation*}
\mathfrak H(q)(s)=\e^{\ii s}\bigl(q(s)+\ii q'(s)\bigr)\in\C\cong\R^2.
\end{equation*}
For real $q$, this gives $\mathfrak H(q)=\cH_q$. In~general, the~tangent need not be parallel to~$v(s)=\ii\e^{\ii s}$, since
\begin{equation}\label{eq:complex-support-velocity}
\bigl(\mathfrak H(q)\bigr)'(s)=\ii\e^{\ii s}\bigl(q(s)+q''(s)\bigr).
\end{equation}

\begin{definition}\label{def:ordinary-branch}
Let~$\cH=\cH_h$ be a~planar hedgehog. For~$r\in\Z_k$, its \emph{unnormalized $(r,k)$-Preserving Branch} is the~curve
\begin{equation*}
Z^{\mathrm{raw}}_{r,k}(h;s)
=\frac1k\sum_{j=0}^{k-1}
R_{-2\uppi(r+1)j/k}\cH_h\left(s+\frac{2\uppi j}{k}\right).
\end{equation*}
Replacing $h$ by~$\widehat h$ gives the~\emph{normalized $(r,k)$-Preserving Branch}
\begin{equation}\label{eq:ordinary-branch-definition}
Z_{r,k}(h;s)
=Z^{\mathrm{raw}}_{r,k}(\widehat h;s)=\frac1k\sum_{j=0}^{k-1}
R_{-2\uppi(r+1)j/k}\cH_{\widehat h}\left(s+\frac{2\uppi j}{k}\right),
\end{equation}
whose image we denote by
\begin{equation*}
\cZ_{r,k}(\cH_h)=Z_{r,k}(h;\R).
\end{equation*}
Unless otherwise stated, the~$(r,k)$-Preserving Branch is the~normalized one. We write $Z_{r,k}(s)$ when $h$ is understood. All sums of~branches are taken at~the~same parameter~$s$. Oriented areas and singularities refer to~the~given parameterization.
\end{definition}

By~\eqref{eq:ordinary-normalized-curve}, normalization affects at~most two branches,
\begin{equation*}
Z_{r,k}(h;s)
=Z^{\mathrm{raw}}_{r,k}(h;s)
-\ind_{\{r=-1\}}S(\cH)-\ind_{\{r=0\}}a_0u(s).
\end{equation*}
Here the~indices are taken in~$\Z_k$. The~translation for~$r\equiv-1\pmod k$ preserves oriented area. For~$r\equiv0\pmod k$, removing the~circular term subtracts $\uppi a_0^2$ from the~oriented area, as~in~\eqref{eq:ordinary-area}.

\begin{theorem}\label{thm:ordinary-branch-filter}
Let
\begin{equation*}
\widehat h(s)=\sum_{n\in\Z}c_n\e^{\ii ns},
\qquad c_{-n}=\overline{c_n},
\qquad c_0=c_1=c_{-1}=0.
\end{equation*}
For every $r\in\Z_k$, we have
\begin{align}
(E_{r,k}\widehat h)(s)&=\sum_{\substack{|n|\geqslant2\\n\equiv r\;(\mathrm{mod}\,k)}}c_n\e^{\ii ns},\label{eq:ordinary-branch-amplitude}\\
Z_{r,k}(h;s)&=\mathfrak H\bigl(E_{r,k}\widehat h\bigr)(s)
=\sum_{\substack{|n|\geqslant2\\n\equiv r\;(\mathrm{mod}\,k)}}
(1-n)c_n\e^{\ii(n+1)s}.
\label{eq:ordinary-branch-Fourier}
\end{align}
Moreover,
\begin{align}
Z_{r,k}\left(h;s+\frac{2\uppi}{k}\right)
&=R_{2\uppi(r+1)/k}Z_{r,k}(h;s),\label{eq:ordinary-branch-rotation}\\
\cH_{\widehat h}(s)
&=\sum_{r\in\Z_k}Z_{r,k}(h;s).
\label{eq:ordinary-branch-resolution}
\end{align}
Rotating the~arc $s\in[0,2\uppi/k]$ successively through $2\uppi(r+1)/k$ generates the~entire branch. This rotation has order $k/\gcd(k,r+1)$.
\end{theorem}

\begin{proof}
The~shift $T_k$ multiplies $\e^{\ii ns}$ by~$\e^{2\uppi\ii n/k}$. Thus the~sum in~\eqref{eq:complex-projector-ordinary} retains precisely the~frequencies $n\equiv r\pmod k$, proving~\eqref{eq:ordinary-branch-amplitude}. The~$j$th rotated point in~\eqref{eq:ordinary-branch-definition} is
\begin{equation*}
R_{-2\uppi(r+1)j/k}\cH_{\widehat h}\left(s+\frac{2\uppi j}{k}\right)
=\e^{\ii s}\e^{-2\uppi\ii rj/k}\left(\widehat h\left(s+\frac{2\uppi j}{k}\right)+\ii\widehat h'\left(s+\frac{2\uppi j}{k}\right)\right).
\end{equation*}
Averaging over~$j$ gives $\mathfrak H\bigl(E_{r,k}\widehat h\bigr)$. Since $\mathfrak H$ sends $\e^{\ii ns}$ to~$(1-n)\e^{\ii(n+1)s}$, we obtain~\eqref{eq:ordinary-branch-Fourier}.

Every frequency in~this last series is congruent to~$r+1$ modulo~$k$. Hence shifting $s$ by~$2\uppi/k$ rotates the~branch through~$2\uppi(r+1)/k$, a~rotation of~order $k/\gcd(k,r+1)$. Finally, applying $\mathfrak H$ to~$\sum_rE_{r,k}\widehat h=\widehat h$ gives~\eqref{eq:ordinary-branch-resolution}.
\end{proof}

\begin{remark}\label{rem:branch-versus-support}
The~weights in~\eqref{eq:ordinary-branch-definition} rotate points in~the~plane. The~resulting branch need not admit a~real support function in~the~given parameter, since its velocity need not be parallel to~$v(s)$ by~\eqref{eq:complex-support-velocity}.
\end{remark}

To~obtain a~real support function, we sum the~complex Fourier components indexed by~$r$ and~$-r$, counting each index only once.

Let~$[r]=\{r,-r\}\subset\Z_k$ be the~sign orbit of~$r$, and let
\begin{equation*}
\mathfrak R_k=\bigl\{[r]\colon r\in\Z_k\bigr\}
\end{equation*}
be the~set of~sign orbits. We shall use the~canonical representatives
\begin{equation*}
\cR_k=\left\{0,1,\ldots,\left\lfloor\frac{k}{2}\right\rfloor\right\}.
\end{equation*}
Define the~real isotypic projector by
\begin{equation}\label{eq:real-projector-ordinary}
\Pi_{[r],k}=
\begin{cases}
E_{r,k},&2r\equiv0\pmod k,\\
E_{r,k}+E_{-r,k},&2r\not\equiv0\pmod k.
\end{cases}
\end{equation}
For a~smooth real-valued function~$f$, we call $\Pi_{[r],k}f$ the~\emph{real $(r,k)$-Fourier component} of~$f$. Pairing the~weights in~\eqref{eq:complex-projector-ordinary} gives
\begin{equation}\label{eq:cosine-projector-ordinary}
(\Pi_{[r],k}f)(s)
=\frac{c_{r,k}}{k}\sum_{j=0}^{k-1}
\cos\left(\frac{2\uppi rj}{k}\right)f\left(s+\frac{2\uppi j}{k}\right),
\end{equation}
where
\begin{equation*}
c_{r,k}=
\begin{cases}
1,&2r\equiv0\pmod k,\\
2,&2r\not\equiv0\pmod k.
\end{cases}
\end{equation*}

\begin{definition}\label{def:ordinary-rk}
Let~$\cH$ be a~hedgehog with support function $h$ and normalization $\widehat h$ as~in~\eqref{eq:ordinary-normalization}. For~$[r]\in\mathfrak R_k$, the~\emph{$(r,k)$-Preserving Set} of~$\cH$ is the~hedgehog
\begin{equation*}
\cP_{[r],k}(\cH)=\cH_{p_{[r],k}},
\qquad
p_{[r],k}=\Pi_{[r],k}\widehat h.
\end{equation*}
Thus $p_{[r],k}$ is the~real $(r,k)$-Fourier component of~$\widehat h$. In~particular, $\cP_{[r],k}=\cP_{[-r],k}$.
\end{definition}

By~linearity of~$\mathfrak H$, we have
\begin{equation}\label{eq:ordinary-realification2}
\cP_{[r],k}(s)=\begin{cases}
Z_{r,k}(h;s),&2r\equiv0\pmod k,\\
Z_{r,k}(h;s)+Z_{-r,k}(h;s),&2r\not\equiv0\pmod k.
\end{cases}
\end{equation}
\begin{remark}\label{rem:complex-obstruction}
For a~self-conjugate remainder, $E_{r,k}\widehat h$ is real, so the~branch itself is a~hedgehog. In~particular, $\cZ_{0,k}=\cP_{[0],k}$ is the~normalized $k$th Order Preserving Set of~\cite{SafarewiczZwier2026}. For~$r\not\equiv-r\pmod k$, both branches may be immersions even when their sum has cusps.

The~averaging operator in~Kwong's higher order Chernoff inequalities~\cite{Kwong2024} uses the~angles $(2j+1)\uppi/k$, $0\leqslant j<k$. Applying it twice gives $E_{0,k}h=a_0+p_{[0],k}$, since each multiple of~$2\uppi/k$ occurs exactly $k$ times modulo~$2\uppi$ in~the~sum of~two such angles.
\end{remark}

\begin{example}\label{ex:ordinary-rk-k4}
For~$k=4$, the~sign orbits are $[0]=\{0\}$, $[2]=\{2\}$, and~$[1]=\{1,3\}$. Consider the~oval $\cO=\cH_h$ with support function
\begin{equation}\label{eq:k1-example-support}
h(s)=25+2\cos(s)-\sin(s)+2\cos(2s)+\sin(3s)+\frac{1}{2}\cos(4s),
\end{equation}
which satisfies $h(s)+h''(s)=25-6\cos(2s)-8\sin(3s)-\frac{15}{2}\cos(4s)\geqslant \frac{7}{2}$ for all~$s\in\R$. Here $\overline w=2a_0=50$ and~$S(\cO)=(2,-1)$, so~\eqref{eq:ordinary-normalization} yields the~normalized support function
\begin{equation*}
\widehat h(s)=2\cos(2s)+\sin(3s)+\frac{1}{2}\cos(4s).
\end{equation*}
The~four branches in~Figure~\ref{fig:ordinary-branches-k4} are
\begin{align*}
Z_{0,4}(s)&=\tfrac12\cos(4s)u(s)-2\sin(4s)v(s),&
Z_{1,4}(s)&=\bigl(2\sin(2s),2\cos(2s)\bigr),\\
Z_{2,4}(s)&=2\cos(2s)u(s)-4\sin(2s)v(s),&
Z_{3,4}(s)&=\bigl(-\sin(4s),\cos(4s)\bigr).
\end{align*}
The~self-conjugate branches already give $\cP_{[0],4}=\cH_{\frac12\cos(4s)}$ and~$\cP_{[2],4}=\cH_{2\cos(2s)}$. The~remaining pair gives
\begin{equation*}
\cP_{[1],4}(s)=Z_{1,4}(s)+Z_{3,4}(s)=\sin(3s)u(s)+3\cos(3s)v(s).
\end{equation*}
The~branches $Z_{1,4}$ and~$Z_{3,4}$ trace circles of~radii $2$ and~$1$, respectively. Their sum traces a~three-cusped hedgehog twice, with six singular parameters in~$[0,2\uppi)$ (see~Figure~\ref{fig:ordinary-pairing-k4}). The~self-conjugate branches $\cZ_{0,4}(\cO)$ and~$\cZ_{2,4}(\cO)$ have eight and four ordinary cusps, respectively.

\begin{figure}[!htbp]
\centering
\includegraphics[width=\linewidth]{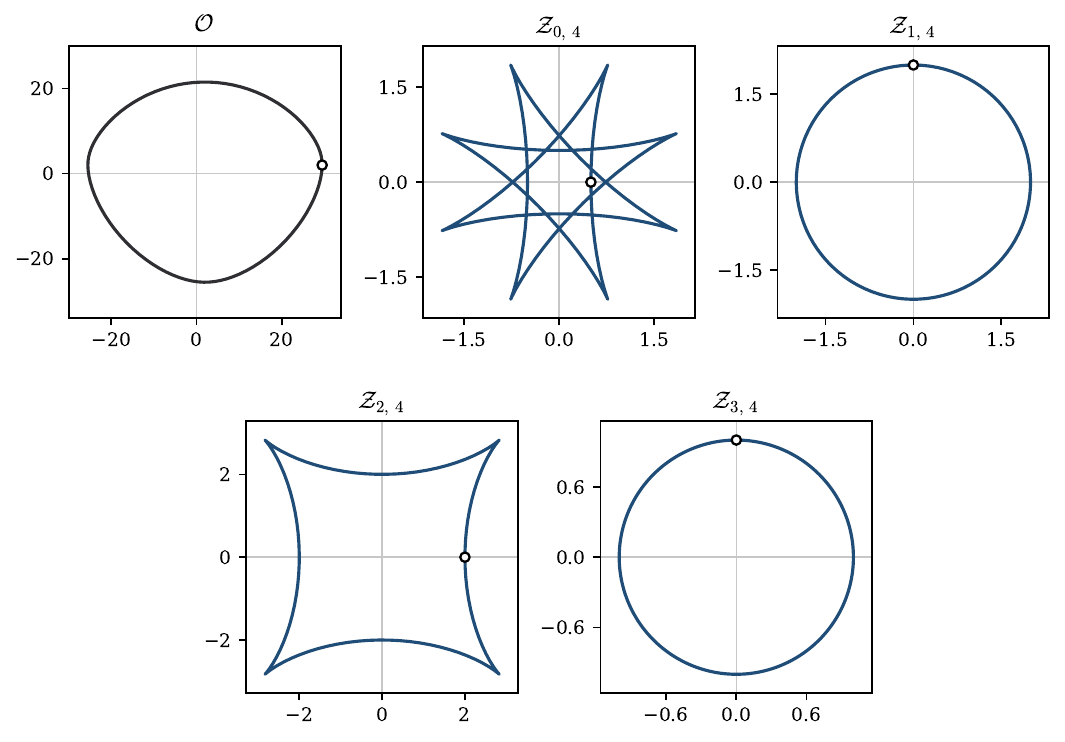}
\caption{The~oval defined by~\eqref{eq:k1-example-support} and its $(r,4)$-Preserving Branches $\cZ_{r,4}(\cO)$ ($r=0,1,2,3$). Each curve is displayed at~its own natural scale, with the~white dot marking $s=0$}
\label{fig:ordinary-branches-k4}
\end{figure}

\begin{figure}[!htbp]
\centering
\includegraphics[width=\linewidth]{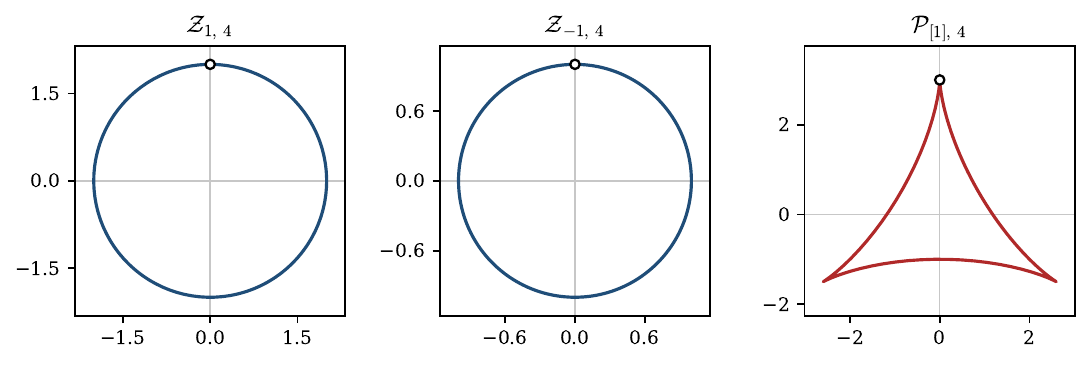}
\caption{For the~oval in~\eqref{eq:k1-example-support}, the~circular branches $\cZ_{1,4}(\cO)$ and~$\cZ_{-1,4}(\cO)=\cZ_{3,4}(\cO)$ sum parameterwise to~the~$3$-cusped $(1,4)$-Preserving Set $\cP_{[1],4}(\cO)$}
\label{fig:ordinary-pairing-k4}
\end{figure}
\end{example}

\begin{figure}[!htbp]
\centering
\includegraphics[width=\linewidth]{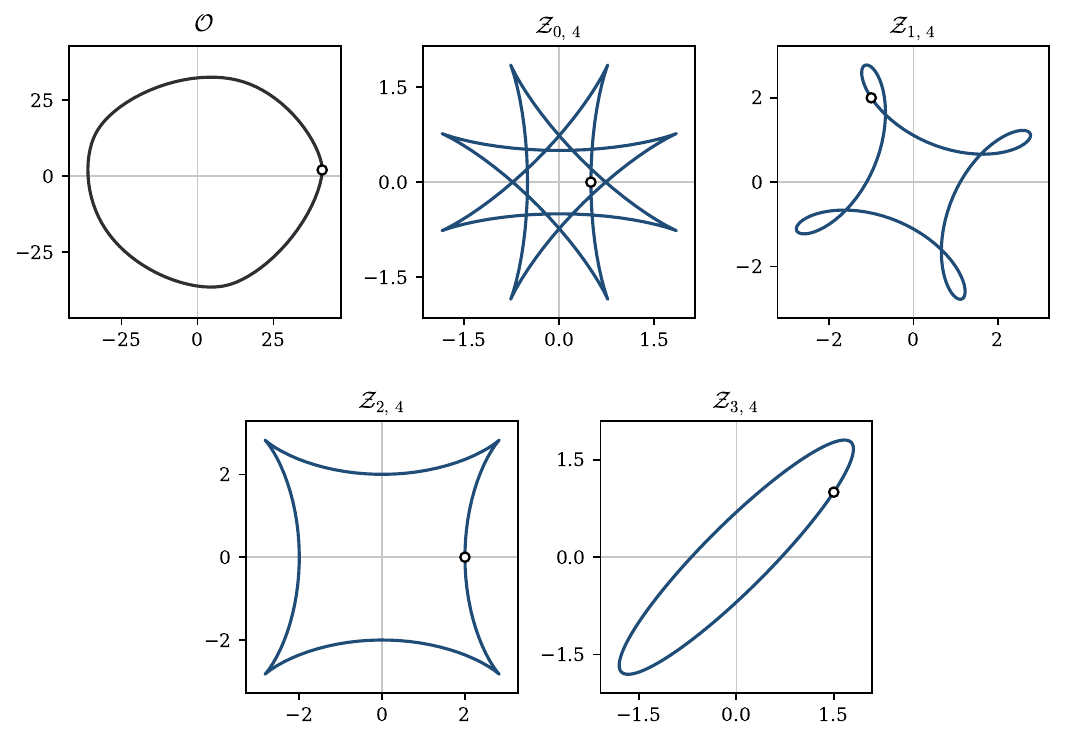}
\caption{The~oval defined by~\eqref{eq:k4-example-support} and its $(r,4)$-Preserving Branches $\cZ_{r,4}(\cO)$ ($r=0,1,2,3$). Each curve is displayed at~its own natural scale, with the~white dot marking $s=0$}
\label{fig:ordinary-branches-k4-1}
\end{figure}

\begin{figure}[!htbp]
\centering
\includegraphics[width=\linewidth]{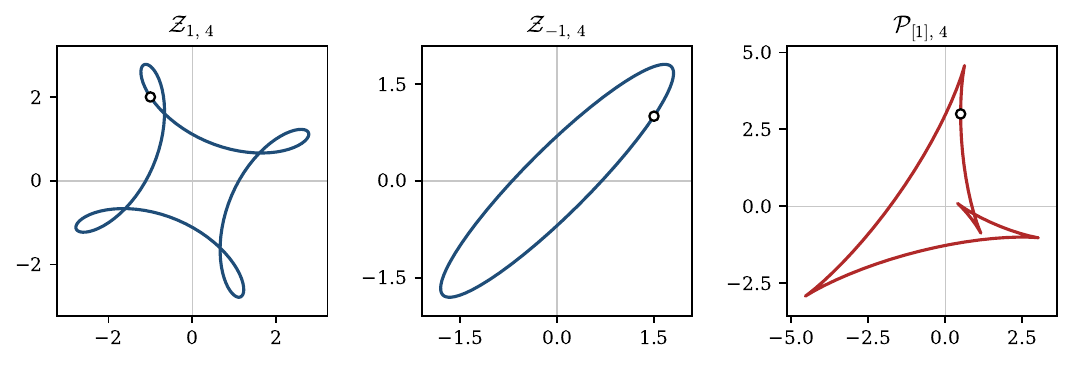}
\caption{For the~oval in~\eqref{eq:k4-example-support}, the~smooth immersed branches $\cZ_{1,4}(\cO)$ and~$\cZ_{-1,4}(\cO)=\cZ_{3,4}(\cO)$ sum parameterwise to~the~$5$-cusped $(1,4)$-Preserving Set $\cP_{[1],4}(\cO)$}
\label{fig:ordinary-pairing-k4-1}
\end{figure}

\begin{example}\label{ex:ordinary-rk-k4-1}
Keep $k=4$ and add a~fifth harmonic to~\eqref{eq:k1-example-support}, increasing the~constant term to~preserve strict convexity. The~new oval $\cO=\cH_h$ has support function
\begin{equation}\label{eq:k4-example-support}
h(s)=36+2\cos(s)-\sin(s)+2\cos(2s)+\sin(3s)+\tfrac12\cos(4s)+\tfrac12\cos(5s),
\end{equation}
with $h+h''\geqslant\frac{5}{2}>0$. After normalization, the~only change is the~additional term $\frac{1}{2}\cos(5s)$. Since~$5\equiv1\pmod4$, the~two self-conjugate branches are unchanged, and the~other two become
\begin{align*}
Z_{1,4}(h;s)&=\bigl(2\sin(2s)-\cos(6s),\,2\cos(2s)-\sin(6s)\bigr),\\
Z_{3,4}(h;s)&=\left(\frac{3}{2}\cos(4s)-\sin(4s),\,\cos(4s)-\frac{3}{2}\sin(4s)\right).
\end{align*}
Both are immersions (see~Figure~\ref{fig:ordinary-branches-k4-1}). The~first traces a~four-looped hypotrochoid twice and the~second traces an~ellipse four times. The~ellipse admits a~real support function in~its normal angle, but $s$ is not that angle. Indeed, $Z_{3,4}'(0)=(-4,-6)$ is not parallel to~$v(0)=(0,1)$.

Their pointwise sum $\cP_{[1],4}(\cO)=\cH_{\sin(3s)+\frac{1}{2}\cos(5s)}$ has signed radius of~curvature
\begin{equation*}
\rho_{[1],4}(s)=-8\sin(3s)-12\cos(5s)
\end{equation*}
with ten simple zeros in~$[0,2\uppi)$. Indeed, the~sign alternates at~successive extrema of~$\cos(5s)$, and a~trigonometric polynomial of~degree five has at~most ten zeros counted with multiplicity. Thus the~sum traces a~five-cusped hedgehog twice (see~Figure~\ref{fig:ordinary-pairing-k4-1}).
\end{example}

The~two examples illustrate the~effect of~adding a~single harmonic. In~general, the~remainder of~its order determines which Preserving Set changes.
\begin{theorem}\label{thm:ordinary-filter}
Let~$h$ be as~in~\eqref{eq:ordinary-Fourier}. Then
\begin{equation}\label{eq:ordinary-filter}
p_{[r],k}(s)
=\sum_{\substack{n\geqslant2\\ n\equiv\pm r\;(\mathrm{mod}\,k)}}
\bigl(a_n\cos(ns)+b_n\sin(ns)\bigr).
\end{equation}
Moreover,
\begin{equation}\label{eq:ordinary-resolution}
\widehat h=\sum_{[r]\in\mathfrak R_k}p_{[r],k}
\end{equation}
and the~ranges of~distinct projectors are orthogonal with respect to~both the~$L^2$ inner product and the~area form~\eqref{eq:mixed-area-form}.
\end{theorem}

\begin{proof}
By~\eqref{eq:ordinary-branch-amplitude} and~\eqref{eq:real-projector-ordinary}, $\Pi_{[r],k}$ retains precisely the~exponentials with $n\equiv\pm r\pmod k$, each counted once. Combining the~terms at~$n$ and~$-n$ gives~\eqref{eq:ordinary-filter}. The~sign orbits partition $\Z_k$, proving~\eqref{eq:ordinary-resolution}. Distinct orbits have disjoint frequencies and are therefore $L^2$-orthogonal. Differentiation preserves these frequencies, so the~same orthogonality holds for~\eqref{eq:mixed-area-form}.
\end{proof}

\begin{corollary}\label{cor:ordinary-singleton}
The~Preserving Set $\cP_{[r],k}(\cH)$ is the~singleton $\{0\}$ if~and only if~all Fourier coefficients of~$h$ with~$n\geqslant2$ and~$n\equiv\pm r\pmod k$ vanish.
\end{corollary}

\begin{proposition}\label{prop:ordinary-recurrence}
Every $p=p_{[r],k}$ satisfies
\begin{equation}\label{eq:ordinary-recurrence}
p\left(s+\frac{4\uppi}{k}\right)-2\cos\left(\frac{2\uppi r}{k}\right)p\left(s+\frac{2\uppi}{k}\right)+p(s)=0.
\end{equation}
If~$r=0$, then~$p\left(s+\frac{2\uppi}{k}\right)=p(s)$. If~$k$ is even and~$r=\frac{k}{2}$, then~$p\left(s+\frac{2\uppi}{k}\right)=-p(s)$.
\end{proposition}

\begin{proof}
Each exponential in~$p_{[r],k}$ is an~eigenfunction of~$T_k$ with eigenvalue $\e^{\ii\frac{2\uppi r}{k}}$ or~$\e^{-\ii\frac{2\uppi r}{k}}$. Both values are roots of
\begin{equation*}
\left(x-\e^{\ii\frac{2\uppi r}{k}}\right)\left(x-\e^{-\ii\frac{2\uppi r}{k}}\right)
=x^2-2\cos\left(\frac{2\uppi r}{k}\right)x+1,
\end{equation*}
which gives~\eqref{eq:ordinary-recurrence}. The~last two assertions follow directly from~\eqref{eq:cosine-projector-ordinary}.
\end{proof}

For each~$s$, the~points $\cH_{\widehat h}\left(s+\frac{2\uppi j}{k}\right)$, $j=0,\ldots,k-1$, form an~isogonal $k$-tuple of~contact points~\cite{SafarewiczZwier2026}. To~align their normal directions with~$u(s)$, set
\begin{equation*}
X_j(s)=R_{-2\uppi j/k}\cH_{\widehat{h}}\left(s+\frac{2\uppi j}{k}\right),
\qquad j=0,\ldots,k-1.
\end{equation*}

\begin{theorem}\label{thm:ordinary-geometric}
The~$(r,k)$-Preserving Set is parameterized by
\begin{equation}\label{eq:ordinary-geometric}
\cP_{[r],k}(s)
=\frac{c_{r,k}}{k}\sum_{j=0}^{k-1}
\cos\left(\frac{2\uppi rj}{k}\right)X_j(s).
\end{equation}
Thus $\cP_{[r],k}(s)$ is $c_{r,k}$ times the~cosine coefficient of~the~rotated contact points, with the~discrete Fourier transform normalized by~$1/k$.
\end{theorem}

\begin{proof}
Since $X_j(s)=\widehat h\left(s+\frac{2\uppi j}{k}\right)u(s)+\widehat h'\left(s+\frac{2\uppi j}{k}\right)v(s)$, the~sum in~\eqref{eq:ordinary-geometric} equals $p_{[r],k}(s)u(s)+p_{[r],k}'(s)v(s)$ by~\eqref{eq:cosine-projector-ordinary}. This is $\cP_{[r],k}(s)$ by~definition.
\end{proof}

In~the~same frame, \eqref{eq:ordinary-branch-definition} becomes
\begin{equation}\label{eq:branch-contact}
Z_{r,k}(s)=\frac{1}{k}\sum_{j=0}^{k-1}
\e^{-\ii \frac{2\uppi rj}{k}}X_j(s).
\end{equation}
For the~canonical representative $r\in\cR_k$, define the~sine companion
\begin{equation}\label{eq:ordinary-sine-companion}
\mathcal{Q}_{[r],k}(s)=\frac{c_{r,k}}{k}\sum_{j=0}^{k-1}
\sin\left(\frac{2\uppi rj}{k}\right)X_j(s),
\end{equation}
where $c_{r,k}$ is as~in~\eqref{eq:cosine-projector-ordinary}. The~same argument with sine weights shows that $\mathcal{Q}_{[r],k}$ is a~hedgehog. Expanding the~exponential in~\eqref{eq:branch-contact} gives
\begin{align}
\label{eq:ordinary-branch-pair-relations}
\begin{aligned}
\cP_{[r],k}&=\frac{c_{r,k}}{2}\bigl(Z_{r,k}+Z_{-r,k}\bigr),
&\mathcal{Q}_{[r],k}&=\ii\frac{c_{r,k}}{2}\bigl(Z_{r,k}-Z_{-r,k}\bigr),\\
Z_{r,k}&=\frac{1}{c_{r,k}}\bigl(\cP_{[r],k}-\ii \mathcal{Q}_{[r],k}\bigr),
&Z_{-r,k}&=\frac{1}{c_{r,k}}\bigl(\cP_{[r],k}+\ii \mathcal{Q}_{[r],k}\bigr).
\end{aligned}
\end{align}
Here multiplication by~$\ii$ rotates the~plane through~$\uppi/2$. Thus the~two companions determine both branches.

\begin{proposition}\label{prop:ordinary-companion}
For~$r\in\cR_k$, the~companion pair satisfies
\begin{align*}
\begin{pmatrix}
\cP_{[r],k}\left(s+\frac{2\uppi}{k}\right)\\
\mathcal{Q}_{[r],k}\left(s+\frac{2\uppi}{k}\right)
\end{pmatrix}
&=\begin{pmatrix}
\cos\left(\frac{2\uppi r}{k}\right)&\sin\left(\frac{2\uppi r}{k}\right)\\
-\sin\left(\frac{2\uppi r}{k}\right)&\cos\left(\frac{2\uppi r}{k}\right)
\end{pmatrix}
\begin{pmatrix}
R_{2\uppi/k}\cP_{[r],k}(s)\\
R_{2\uppi/k}\mathcal{Q}_{[r],k}(s)
\end{pmatrix}.
\end{align*}
\end{proposition}

\begin{proof}
The~identity $X_{j-1}\left(s+\frac{2\uppi}{k}\right)=R_{2\uppi/k} X_j(s)$ holds with indices taken modulo~$k$. Reindexing~\eqref{eq:ordinary-geometric} and~\eqref{eq:ordinary-sine-companion} and applying the~angle subtraction formulas to~$\cos\left(\frac{2\uppi r(j-1)}{k}\right)$ and~$\sin\left(\frac{2\uppi r(j-1)}{k}\right)$ gives the~formula.
\end{proof}

For~$k>2$, consider the~$k$ lines
\begin{equation*}
\left\langle x,u\left(s+\frac{2\uppi j}{k}\right)\right\rangle=h\left(s+\frac{2\uppi j}{k}\right),\qquad j=0,\ldots,k-1.
\end{equation*}
Let~$\Omega_k(s)$ be the~arithmetic mean of~the~intersections of~consecutive lines, with indices taken modulo~$k$. For an~oval, these intersections are the~vertices of~the~circumscribed equiangular $k$-gon. The~definition also applies to~a~hedgehog, even if~some vertices coincide. The~vertex formula in~\cite{SafarewiczZwier2026} gives
\begin{equation}\label{eq:centroid-known}
\Omega_k(s)=\frac{2}{k}\sum_{j=0}^{k-1}h\left(s+\frac{2\uppi j}{k}\right)u\left(s+\frac{2\uppi j}{k}\right).
\end{equation}
\begin{corollary}\label{cor:centroid-block}
For~$k>2$, let $p=p_{[1],k}$ and let~$q=q_{[1],k}$ be the~support function of~the~sine companion $\mathcal{Q}_{[1],k}(\cH)$. Then
\begin{equation*}
\Omega_k(s)-S(\cH) =\e^{\ii s}\bigl(p(s)+\ii q(s)\bigr)
=p(s)u(s)+q(s)v(s).
\end{equation*}
\end{corollary}

\begin{proof}
In~\eqref{eq:centroid-known}, the~constant term of~$h$ contributes zero and the~first harmonic contributes $S(\cH)$. Writing $u(s)=\e^{\ii s}$ gives
\begin{equation*}
\Omega_k(s)-S(\cH)
=\frac{2\e^{\ii s}}{k}\sum_{j=0}^{k-1}\e^{2\uppi\ii j/k}\widehat h\left(s+\frac{2\uppi j}{k}\right)
=2\e^{\ii s}(E_{-1,k}\widehat h)(s).
\end{equation*}
By~\eqref{eq:cosine-projector-ordinary} and~\eqref{eq:ordinary-sine-companion},
\begin{equation*}
p=E_{1,k}\widehat h+E_{-1,k}\widehat h,
\qquad
q=\ii\bigl(E_{1,k}\widehat h-E_{-1,k}\widehat h\bigr),
\end{equation*}
so~$p+\ii q=2E_{-1,k}\widehat h$.
\end{proof}

\begin{example}\label{ex:companion-centroid-k3}
For~$k=3$, the~only non-self-conjugate orbit is~$[1]=\{1,2\}$. Consider the~oval $\cO=\cH_h$ with support function
\begin{equation}\label{eq:k3-example-support}
h(s)=15+\cos(s)+2\sin(s)+\cos(2s)+\frac{1}{2}\cos(4s),
\end{equation}
where $h+h''=15-3\cos(2s)-\frac{15}{2}\cos(4s)\geqslant\frac{9}{2}$ and~$S(\cO)=(1,2)$. Since~$2\equiv-1\pmod3$ and~$4\equiv1\pmod3$, the~companions $\cP_{[1],3}(\cO)=\cH_p$ and~$\mathcal{Q}_{[1],3}(\cO)=\cH_q$ have support functions
\begin{equation*}
p(s)=\cos(2s)+\frac{1}{2}\cos(4s),\qquad q(s)=\sin(2s)-\frac{1}{2}\sin(4s).
\end{equation*}
Both signed radii of~curvature have eight simple zeros in~$[0,2\uppi)$. In~each case the~fourth harmonic has amplitude $15/2$ and the~second has amplitude $3$. Hence the~radius alternates in~sign at~successive extrema of~the~fourth harmonic. A~nonzero trigonometric polynomial of~degree four has at~most eight zeros counted with multiplicity. Each zero gives an~ordinary cusp of~the~corresponding parameterized curve. For~$\mathcal Q_{[1],3}$, the~parameters $s=0$ and~$s=\uppi$ give the~same point, since $q$ and~$q'$ vanish at~both (see~Figure~\ref{fig:companion-centroid-k3}).

By~\eqref{eq:ordinary-branch-pair-relations}, the~branch $Z_{1,3}=\tfrac12\bigl(\cP_{[1],3}-\ii\mathcal{Q}_{[1],3}\bigr)$ traces a~six-looped hypotrochoid, while $Z_{2,3}=\tfrac12\bigl(\cP_{[1],3}+\ii\mathcal{Q}_{[1],3}\bigr)$ traces an~ellipse three times. By~Corollary~\ref{cor:centroid-block}, the~centered centroid of~the~circumscribed triangle satisfies
\begin{equation*}
\Omega_3(s)-S(\cO)=\left(\frac{3}{2}\cos(3s),\,\frac{1}{2}\sin(3s)\right),
\end{equation*}
so it too traces an~ellipse three times, with semiaxes $\frac{3}{2}$ and~$\frac{1}{2}$.

\begin{figure}[!htbp]
\centering
\includegraphics[width=\linewidth]{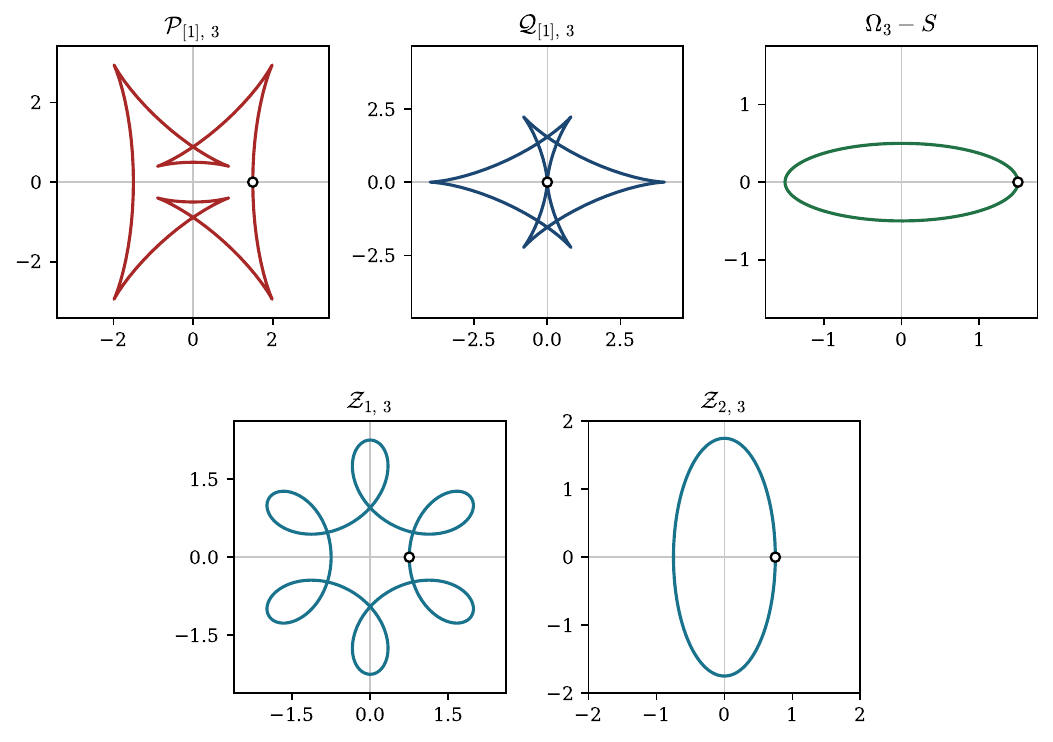}
\caption{The~top row shows the~cosine companion $\cP_{[1],3}(\cO)$, the~sine companion $\mathcal{Q}_{[1],3}(\cO)$, and the~centered centroid locus $\Omega_3(s)-S(\cO)=p(s)u(s)+q(s)v(s)$ of~circumscribed equiangular triangles for the~oval~\eqref{eq:k3-example-support}. The~bottom row shows the~smooth branches $\cZ_{1,3}(\cO)$ and~$\cZ_{2,3}(\cO)=\cZ_{-1,3}(\cO)$ recovered from the~companion pair via~\eqref{eq:ordinary-branch-pair-relations}. The~white dot marks $s=0$}
\label{fig:companion-centroid-k3}
\end{figure}
\end{example}

\begin{remark}
For an~oval, the~Wigner caustic introduced by~Berry~\cite{Berry1977} consists of~the~midpoints of~chords joining points with parallel tangents. It coincides with the~middle hedgehog of~the~enclosed convex body~\cite{Schneider2017}. Higher-dimensional generalizations of~the~Wigner caustic and the~singularities of~affine equidistants of~submanifolds were studied in~\cite{DomitrzJaneczkoRiosRuas2016,DomitrzRios2014,DomitrzRiosRuas2014}. For~$k=2$, the~Constant Width Measure Set of~$\cO$ is~$2\cP_{[0],2}(\cO)$. As~$s$ ranges over $[0,2\uppi)$, the~curve $\cP_{[1],2}(\cO)+S(\cO)$ traces the~Wigner caustic twice~\cite{Zwierzynski2016,Zwierzynski2025}.
\end{remark}

\section{Curvature and singularities}\label{subsec:ordinary-singularities}
\noindent The~singular parameters of~the~$(r,k)$-Preserving Branch and the~$(r,k)$-Preserving Set are determined by~the~complex and real $(r,k)$-Fourier components of~the~normalized signed radius of~curvature, respectively.
\begin{proposition}\label{prop:ordinary-branch-singularities}
Let~$\widehat\rho=\widehat h+\widehat h''$ and put
\begin{equation*}
\eta_{r,k}=E_{r,k}\widehat\rho
=E_{r,k}\widehat h+E_{r,k}\widehat h''.
\end{equation*}
Then
\begin{equation}\label{eq:ordinary-branch-velocity}
Z_{r,k}'(s)=\ii\e^{\ii s}\eta_{r,k}(s).
\end{equation}
The~branch is singular precisely at~the~zeros of~$\eta_{r,k}$. These zeros are invariant under $s\mapsto s+2\uppi/k$. If~there are finitely many in~$[0,2\uppi)$, their number is divisible by~$k$.
\end{proposition}

\begin{proof}
Equation~\eqref{eq:ordinary-branch-velocity} follows from~\eqref{eq:complex-support-velocity} and commutation of~$E_{r,k}$ with differentiation. Moreover,
\begin{equation*}
\eta_{r,k}\left(s+\frac{2\uppi}{k}\right)=\e^{2\uppi\ii r/k}\eta_{r,k}(s),
\end{equation*}
so every zero occurs together with its $k-1$ distinct translates modulo $2\uppi$.
\end{proof}

\begin{proposition}\label{prop:ordinary-curvature}
The~signed radius of~curvature of~$\cP_{[r],k}$ is the~real $(r,k)$-Fourier component of~$\widehat\rho$, given by
\begin{equation}\label{eq:ordinary-curvature-filter}
\rho_{[r],k}(s)
=\frac{c_{r,k}}{k}\sum_{j=0}^{k-1}
\cos\left(\frac{2\uppi rj}{k}\right)\widehat\rho\left(s+\frac{2\uppi j}{k}\right).
\end{equation}
Consequently, $\cP_{[r],k}(s)$ is singular if~and only if~the~discrete cosine Fourier coefficient on~the~right-hand side vanishes.
\end{proposition}

\begin{proof}
Every projector $\Pi_{[r],k}$ commutes with differentiation, so
\begin{equation*}
p_{[r],k}+p_{[r],k}''
=\Pi_{[r],k}(\widehat h+\widehat h'').
\end{equation*}
Now apply~\eqref{eq:cosine-projector-ordinary} and~\eqref{eq:radius}.
\end{proof}

For~$r=0$, \eqref{eq:ordinary-curvature-filter} gives the~mean of~the~$k$ signed radii of~curvature minus $a_0$, recovering the~formula in~\cite{SafarewiczZwier2026}.

For a~non-self-conjugate branch, singularity requires both the~sine and cosine coefficients to~vanish. For the~corresponding Preserving Set, the~cosine coefficient alone suffices. This difference explains the~generic behavior in~Theorem~\ref{thm:generic-singularities}.

\begin{theorem}\label{thm:ordinary-singularities}
Suppose $\cP_{[r],k}(\cH)$ is not a~singleton. For the~Fourier coefficients of~$h$ in~\eqref{eq:ordinary-Fourier}, set
\begin{equation*}
m
=\min\left\{n\geqslant2\colon a_n^2+b_n^2>0,\ n\equiv\pm r\pmod k\right\}.
\end{equation*}
Then $\cP_{[r],k}(\cH)$ has at~least $2m$ singular parameters in~$[0,2\uppi)$.
\end{theorem}

\begin{proof}
The~operator $1+\mathrm d^2/\mathrm d s^2$ multiplies the~$n$th harmonic by~$1-n^2$. Since~$m\geqslant2$, the~first nonzero harmonic of~$\rho_{[r],k}$ still has order~$m$. The~Sturm--Hurwitz theorem~\cite{Hurwitz1903,Hall1986} gives at~least $2m$ zeros on~the~parameter circle, each a~singular parameter by~\eqref{eq:radius}.
\end{proof}
\begin{remark}
Theorem~\ref{thm:ordinary-singularities} counts singular \emph{parameter} values in~$[0,2\uppi)$. If~$p_{[r],k}$ contains only odd harmonics, then~$\cP_{[r],k}(s+\uppi)=\cP_{[r],k}(s)$. For instance, the~six singular parameters in~Figure~\ref{fig:ordinary-pairing-k4} correspond to~three distinct cusps. For~$k=2$, a~parameter of~$\cP_{[1],2}$ is singular precisely when the~two points of~the~oval with normal angles $s$ and~$s+\uppi$ have equal curvature~\cite{DomitrzZwier2020}.
\end{remark}

\begin{theorem}\label{thm:generic-singularities}
Fix an~integer $k\geqslant 2$. Let
\begin{equation*}
\mathscr S^\infty
=C^\infty\bigl(\R/(2\uppi\Z),\R\bigr)
\end{equation*}
with its $C^\infty$ topology, and normalize its elements by~\eqref{eq:ordinary-normalization}.

There is an~open dense subset $\mathscr G_k\subset\mathscr S^\infty$ such that every $h\in\mathscr G_k$ has the~following properties.
\begin{enumerate}[label=\textup{(\alph*)},leftmargin=2.2em]
\item For every $[r]\in\mathfrak R_k$, the~Preserving Set $\cP_{[r],k}(\cH_h)$ is nontrivial and has a~finite, nonempty set of~singular parameters. At~each such parameter the~curve has an~ordinary cusp. Equivalently, every zero of~its signed radius of~curvature
\begin{equation*}
\rho_{[r],k}
=(1+D^2)\Pi_{[r],k}\widehat h
\end{equation*}
is simple, where~$D=\mathrm d/\mathrm d s$.
\item If~$[r]$ is non-self-conjugate, both branches $Z_{r,k}(h;\cdot)$ and~$Z_{-r,k}(h;\cdot)$ are immersions.
\item If~$[r]$ is self-conjugate, the~branch $Z_{r,k}(h;\cdot)$ parameterizes $\cP_{[r],k}(\cH_h)$ and has only ordinary cusps as~singularities.
\end{enumerate}
The~intersection of~$\mathscr G_{k}$ with the~space of~support functions of~smooth strictly convex ovals is open and dense relative to~that space.
\end{theorem}

\begin{proof}
Fix~$h\in\mathscr S^\infty$ and a~sign orbit~$[r]$. Choose $n_r\geqslant2$ with $n_r\equiv r\pmod k$. On~the~parameter circle $\R/(2\uppi\Z)$, consider
\begin{equation*}
h_{a,b}(s)=h(s)+a\cos(n_r s)+b\sin(n_r s).
\end{equation*}
Only the~Preserving Set indexed by~$[r]$ changes. Its signed radius of~curvature becomes
\begin{equation*}
F(s,a,b)=\rho_{[r],k}(s)
+(1-n_r^2)\bigl(a\cos(n_r s)+b\sin(n_r s)\bigr).
\end{equation*}
The~derivative with respect to~$(a,b)$ is $(1-n_r^2)\bigl(\cos(n_r s),\sin(n_r s)\bigr)$, which is everywhere nonzero. Thus $F$ is a~submersion.

If~$[r]$ is non-self-conjugate, the~same perturbation replaces $\eta_{r,k}(s)$ in~\eqref{eq:ordinary-branch-velocity} by
\begin{equation*}
G(s,a,b)=\eta_{r,k}(s)+\frac{1}{2}(1-n_r^2)(a-\ii b)\e^{\ii n_r s}.
\end{equation*}
Its derivative with respect to~$(a,b)$ is a~real-linear isomorphism $\R^2\to\C$ at~every~$s$. Hence $G$ is also a~submersion.

By~parametric transversality~\cite{Hirsch1976}, we can choose arbitrarily small $(a,b)$ for which $F(\cdot,a,b)$ and, when defined, $G(\cdot,a,b)$ are transverse to~zero. The~real function $F(\cdot,a,b)$ then has only simple zeros. Its mean is zero, so it changes sign, and compactness makes its zero set finite. The~complex function $G(\cdot,a,b)$ has no zeros, since the~parameter circle has dimension one and $\{0\}\subset\C$ has real codimension two. The~same holds for its complex conjugate, which governs the~opposite branch.

To~identify the~singularities, put $p=p_{[r],k}$ and~$\rho=p+p''$. Differentiation gives
\begin{align*}
\cH_p'&=\rho v,\\
\cH_p''&=\rho'v-\rho u,\\
\cH_p'''&=(\rho''-\rho)v-2\rho'u.
\end{align*}
At~a~zero $s_0$ of~$\rho$, we obtain
\begin{equation*}
\det\bigl(\cH_p''(s_0),\cH_p'''(s_0)\bigr)
=2\rho'(s_0)^2.
\end{equation*}
By~the~ordinary cusp criterion~\cite{ShibaUmehara2012}, a~zero of~$\rho$ gives a~semicubical cusp precisely when it is simple. This proves the~cusp assertion in~\textup{(a)}. Part~\textup{(b)} follows from~\eqref{eq:ordinary-branch-velocity}, and~\textup{(c)} follows from~\eqref{eq:ordinary-realification2}.

The~functions $h_{a,b}$ tend to~$h$ in~$C^\infty$ as~$(a,b)\to(0,0)$, proving density for each orbit. On~the~compact parameter circle, transversality to~zero is $C^1$-open, and the~projected radii depend continuously on~$h$ in~$C^\infty$. Intersecting these open dense sets over the~finitely many sign orbits gives $\mathscr G_k$. The~same conclusion holds in~the~open cone $h+h''>0$ of~support functions of~smooth strictly convex ovals.
\end{proof}

\section{Circumscribed polygons and their contact points}\label{sec:polygons}

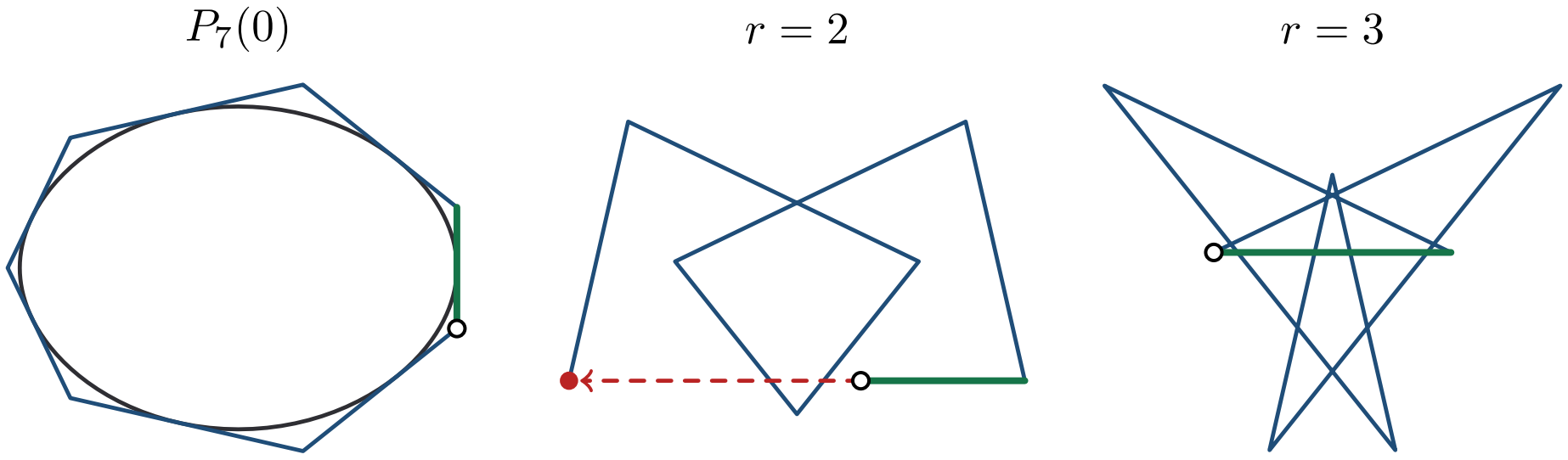
\begin{figure}[!htbp]
\centering
\begin{tikzpicture}[font=\small,line width=.9pt,line join=round,line cap=round]
\begin{scope}[shift={(0,0)}]
\node at (0,1.86) {$P_7(0)$};
\begin{scope}[x=0.148cm,y=0.148cm]
\draw[ovalink] plot[domain=0:360,samples=121,variable=\t] ({10*cos(\t)+2.25*cos(1*\t)-0.75*cos(3*\t)},{10*sin(\t)-2.25*sin(1*\t)-0.75*sin(3*\t)});
\draw[sideblue] (11.5,3.19261) -- (3.40503,9.64814) -- (-8.83643,6.8541) -- (-12.13719,0) -- (-8.83643,-6.8541) -- (3.40503,-9.64814) -- (11.5,-3.19261) -- cycle;
\draw[markgreen,line width=1.5pt] (11.5,-3.19261) -- (11.5,3.19261);
\filldraw[draw=black,fill=white,line width=.75pt] (11.5,-3.19261) circle[radius=1.8pt];
\end{scope}
\end{scope}
\begin{scope}[shift={(4.35,0)}]
\node at (0,1.86) {$r=2$};
\begin{scope}[x=0.20003cm,y=0.20003cm]
\draw[sideblue] (2.48835,-4.3964) -- (8.87358,-4.3964) -- (6.56963,5.69787) -- (-4.74319,0.2499) -- (0,-5.69787) -- (4.74319,0.2499) -- (-6.56963,5.69787) -- (-8.87358,-4.3964);
\draw[markgreen,line width=1.5pt] (2.48835,-4.3964) -- (8.87358,-4.3964);
\draw[gapred,dashed,->,shorten >=2.5pt] (2.48835,-4.3964) -- (-8.87358,-4.3964);
\filldraw[draw=gapred,fill=gapred,line width=.75pt] (-8.87358,-4.3964) circle[radius=1.65pt];
\filldraw[draw=black,fill=white,line width=.75pt] (2.48835,-4.3964) circle[radius=1.8pt];
\end{scope}
\end{scope}
\begin{scope}[shift={(8.52,0)}]
\node at (0,1.86) {$r=3$};
\begin{scope}[x=0.28928cm,y=0.28928cm]
\draw[sideblue] (-3.19261,0.41608) -- (3.19261,0.41608) -- (-6.13589,4.90845) -- (1.69282,-4.90845) -- (0,2.5083) -- (-1.69282,-4.90845) -- (6.13589,4.90845) -- (-3.19261,0.41608);
\draw[markgreen,line width=1.5pt] (-3.19261,0.41608) -- (3.19261,0.41608);
\filldraw[draw=black,fill=white,line width=.75pt] (-3.19261,0.41608) circle[radius=1.8pt];
\end{scope}
\end{scope}
\end{tikzpicture}
\caption{The~heptagon circumscribed about the~oval $h(s)=10+\tfrac32\cos(2s)$ and two chains with the~same successive side lengths, drawn at~different scales. The~white dot and the~green segment mark the~start and the~first side. The~red arrow shows the~displacement for~$r=2$. The~chain closes for~$r=3$}
\label{fig:heptagon-gap}
\end{figure}

\noindent
Consider an~equiangular heptagon circumscribed about an~oval. Construct a~polygonal chain by~taking the~same side lengths in~the~same order, but turning through~$6\uppi/7$ instead of~$2\uppi/7$ after each step. Will the~resulting chain still close? Figure~\ref{fig:heptagon-gap} shows an~oval for which the~answer is yes in~every orientation, whereas turning through~$4\uppi/7$ never gives a~closed chain. We show that the~displacement of~the~chain determines an~individual Preserving Set.

Let~$k\geqslant3$. Denote by~$P_k(s)$ the~equiangular $k$-gon circumscribed about~$\cO$ whose $j$th side has outer unit normal
\begin{equation*}
u\left(s+\frac{2\uppi j}{k}\right),\qquad j=0,\ldots,k-1.
\end{equation*}
Write~$\ell_j(s)$ for the~length of~this side. Increasing~$s$ by~$2\uppi/k$ shifts the~indices cyclically by~one.

\medskip
\noindent\textit{Side lengths and closure.}
The~classical relation between support numbers and side lengths goes back to~Meissner~\cite[Section~IV]{Meissner1909}. See also~\cite[Section~3]{ArnoldEtAl2017} for discrete hedgehogs and~\cite[Section~3]{Izmestiev2015} for the~spectrum of~the~corresponding matrix.

\begin{lemma}\label{lem:side-lengths}
For every~$r\in\Z_k$,
\begin{equation}\label{eq:side-transform}
\frac1k\sum_{j=0}^{k-1}\ell_j(s)\e^{-2\uppi\ii rj/k}
=\frac{2\bigl(\cos(2\uppi r/k)-\cos(2\uppi/k)\bigr)}{\sin(2\uppi/k)}(E_{r,k}h)(s).
\end{equation}
\end{lemma}

\begin{proof}
The~line $x=h(s)u(s)+t v(s)$ meets its two adjacent supporting lines at~the~values of~$t$ determined by the equation:
\begin{equation*}
h\left(s\pm\frac{2\uppi}{k}\right)
=h(s)\cos\left(\frac{2\uppi}{k}\right)\pm t\sin\left(\frac{2\uppi}{k}\right).
\end{equation*}
Subtracting these values gives
\begin{equation*}
\ell_0(s)\sin\left(\frac{2\uppi}{k}\right)
=h\left(s-\frac{2\uppi}{k}\right)+h\left(s+\frac{2\uppi}{k}\right)
-2h(s)\cos\left(\frac{2\uppi}{k}\right).
\end{equation*}
Now apply~$E_{r,k}$ to~both sides. The~result follows from
\begin{equation*}
\ell_j(s)=\ell_0\left(s+\frac{2\uppi j}{k}\right),\qquad
(E_{r,k}h)\left(s\pm\frac{2\uppi}{k}\right)=\e^{\pm 2\uppi\ii r/k}(E_{r,k}h)(s).\qedhere
\end{equation*}
\end{proof}

Start in~the~direction~$u(0)$, take successive steps of~lengths $\ell_0(s),\ldots,\ell_{k-1}(s)$ and turn through~$2\uppi r/k$ after each step. The~displacement is
\begin{equation*}
D_{r,k}(s)=\sum_{j=0}^{k-1}\ell_j(s)\e^{2\uppi\ii rj/k}.
\end{equation*}
For~$r=1$ the~chain traces a~copy of~$P_k(s)$ and always closes. For~$2r=k$ the~steps alternate along a~line.

\begin{theorem}\label{thm:polygon-closure}
Let~$2\leqslant r\leqslant\left\lfloor k/2\right\rfloor$. The~support function of~the~$(r,k)$-Preserving Set is
\begin{equation}\label{eq:polygon-recovery}
p_{[r],k}(s)=
\frac{c_{r,k}\sin(2\uppi/k)}
{2k\bigl(\cos(2\uppi r/k)-\cos(2\uppi/k)\bigr)}
\operatorname{Re}D_{r,k}(s).
\end{equation}
The~following conditions are equivalent.
\begin{enumerate}[label=\textup{(\alph*)},leftmargin=2.2em]
\item $\cP_{[r],k}(\cO)=\{0\}$.
\item For every~$s$, $\displaystyle\sum_{j=0}^{k-1}\ell_j(s)\cos\left(\frac{2\uppi rj}{k}\right)=0$.
\item For every~$s$, the~chain with turning angle~$2\uppi r/k$ closes.
\end{enumerate}
\end{theorem}

\begin{proof}
The~constant and first harmonics do not contribute to~$E_{r,k}h$. Since $\cos(2\uppi r/k)\ne\cos(2\uppi/k)$, taking real parts in~\eqref{eq:side-transform} and using~\eqref{eq:cosine-projector-ordinary} gives~\eqref{eq:polygon-recovery}. Thus \textup{(a)} and~\textup{(b)} are equivalent. If~\textup{(b)} holds, then both $D_{r,k}(s)$ and
\begin{equation*}
D_{r,k}\left(s+\frac{2\uppi}{k}\right)=\e^{-2\uppi\ii r/k}D_{r,k}(s)
\end{equation*}
have zero real part. This forces $D_{r,k}(s)=0$ unless $2r=k$, in~which case the~displacement is real and the~conclusion is immediate. Clearly \textup{(c)} implies~\textup{(b)}.
\end{proof}

For the~oval in~Figure~\ref{fig:heptagon-gap}, $h+h''\geqslant11/2$. The~only nonconstant harmonic of~$h$ has order~$2$. Hence $(E_{3,7}h)(s)=0$ and $(E_{2,7}h)(s)=\tfrac34\e^{2\ii s}$. By~\eqref{eq:side-transform},
\begin{equation*}
D_{3,7}(s)=0,\qquad
|D_{2,7}(s)|=\frac{21\bigl(\cos(2\uppi/7)-\cos(4\uppi/7)\bigr)}{2\sin(2\uppi/7)}>0
\end{equation*}
for every~$s$.

\medskip
\noindent\textit{Two centroids.}
The~points of~contact of~$P_k(s)$ form an~inscribed $k$-gon with vertex centroid
\begin{equation*}
G_k(s)=\frac1k\sum_{j=0}^{k-1}\cH_h\left(s+\frac{2\uppi j}{k}\right).
\end{equation*}
The~vertex centroid of~$P_k(s)$ is $\Omega_k(s)$ from~\eqref{eq:centroid-known}.

\begin{proposition}\label{prop:two-centers}
We have
\begin{equation}\label{eq:two-centers}
G_k(s)-\Omega_k(s)=\frac{\ii}{2}\Omega_k'(s).
\end{equation}
The~following conditions are equivalent.
\begin{enumerate}[label=\textup{(\alph*)},leftmargin=2.2em]
\item $\cP_{[1],k}(\cO)=\{0\}$.
\item The~two centroids coincide for every~$s$.
\item At~least one of~the~two centroids is independent of~$s$.
\end{enumerate}
In~this case both centroids equal~$S(\cO)$.
\end{proposition}

\begin{proof}
Since $\ii u=v$ and $\ii v=-u$, we have
\begin{equation*}
2h(s)u(s)+\ii\frac{\dd}{\dd s}\bigl(h(s)u(s)\bigr)
=h(s)u(s)+h'(s)v(s)=\cH_h(s).
\end{equation*}
Averaging this identity at~$s+2\uppi j/k$ for~$j=0,\ldots,k-1$ gives~\eqref{eq:two-centers} by~\eqref{eq:centroid-known}.

By~Corollary~\ref{cor:centroid-block}, $\Omega_k-S(\cO)=2\e^{\ii s}E_{-1,k}\widehat h$. The~right-hand side has mean zero and vanishes identically precisely under~\textup{(a)}. Hence \textup{(a)} is equivalent to~constancy of~$\Omega_k$ and, by~\eqref{eq:two-centers}, to~\textup{(b)}. Finally, if~$G_k$ is constant, then $\Omega_k-G_k=C\e^{2\ii s}$ for some constant~$C$. Since $\Omega_k$ is $2\uppi/k$-periodic and $k\geqslant3$, we have~$C=0$.
\end{proof}

\medskip
\noindent\textit{Meissner's classes.}
Table~\ref{tab:meissner} describes five classes of~ovals studied by~Meissner~\cite[Sections~IV--VI and~VIII]{Meissner1909}. In~each row the~geometric condition is equivalent to~the~vanishing of~$\cP_{[r],k}(\cO)$ for all the~listed indices~$r\in\cR_k$.

\begin{table}[!htbp]
\caption{Meissner's classes and the~vanishing of~Preserving Sets}
\label{tab:meissner}
\centering
\small
\begin{tabular}{cll}
\hline
Meissner & Property of~the~polygons $P_k(s)$ & Indices $r$\\
\hline
$U_k$ & Equal perimeters & $r=0$\\
$S_k$ & Common vertex centroid & $r=1$\\
$P_k$ & Regular & $r\geqslant2$\\
$T_k$ & Regular with a~common center & $r\geqslant1$\\
$R_k$ & Regular and congruent & $r\ne1$\\
\hline
\end{tabular}
\end{table}

Indeed, taking $r=0$ in~\eqref{eq:side-transform} gives
\begin{equation}\label{eq:polygon-perimeter}
L(P_k(s))=2k\tan\left(\frac{\uppi}{k}\right)\bigl(a_0+p_{[0],k}(s)\bigr).
\end{equation}
This proves the~first row since $p_{[0],k}$ has mean zero. The~second follows from Proposition~\ref{prop:two-centers}. For the~third, the~side lengths are equal precisely when their nonconstant discrete Fourier coefficients vanish. Those at~$\pm1$ vanish automatically, and Theorem~\ref{thm:polygon-closure} accounts for the~others. Intersecting the~third class with the~second or the~first gives the~last two rows. All the~Preserving Sets vanish precisely for a~circle by~\eqref{eq:ordinary-resolution}.

For~$k=4$ and~$k=5$, regularity in~every orientation is therefore equivalent to~the~single condition $\cP_{[2],k}(\cO)=\{0\}$. The~oval $h(s)=20+\cos(4s)$, for instance, has $h+h''\geqslant5$. All its circumscribed rectangles are squares, although their sizes vary. For regular polygons of~variable size see also~\cite{Goldberg1966}. The~last two rows recover the~common-center condition and the~rotor condition discussed in~\cite[Proposition~4.1 and Remark~4.7]{SafarewiczZwier2026}.

\medskip
\noindent\textit{Inscribed polygons.}
The~discrete Fourier coefficients of~the~vertices of~a~fixed polygon are classical~\cite{Pech2001}. For the~contact polygon, the~coefficient at~$r+1$ detects the~same Preserving Set as the~side lengths at~$r$ whenever $2\leqslant r\leqslant\lfloor k/2\rfloor$. The~construction with contact points also works for~$r=1$.

\begin{theorem}\label{thm:contact-centroid}
Let~$1\leqslant r\leqslant\lfloor k/2\rfloor$ and fix a~point~$X$. For~$j=0,\ldots,k-1$, rotate the~point of~contact of~side~$j$ of~$P_k(s)$ about~$X$ through~$-2\uppi(r+1)j/k$. The~centroid of~the~resulting points is $X+Z_{r,k}(s)$. It coincides with~$X$ for every~$s$ if~and only if~$\cP_{[r],k}(\cO)=\{0\}$.
\end{theorem}

\begin{proof}
Since $r+1$ is not divisible by~$k$, the~centroid is
\begin{equation*}
X+\frac1k\sum_{j=0}^{k-1}\e^{-2\uppi\ii(r+1)j/k}
\left(\cH_h\left(s+\frac{2\uppi j}{k}\right)-X\right)
=X+Z^{\mathrm{raw}}_{r,k}(h;s).
\end{equation*}
Here $Z^{\mathrm{raw}}_{r,k}=Z_{r,k}$ since $r\not\equiv0,-1\pmod k$. By~\eqref{eq:ordinary-branch-Fourier}, it vanishes identically precisely when $c_n=0$ for all $|n|\geqslant2$ with $n\equiv r\pmod k$, since $1-n\ne0$ for these indices. Conjugation gives the~same condition at~$-r$, so Corollary~\ref{cor:ordinary-singleton} completes the~proof.
\end{proof}

\medskip
\noindent\textit{Alternating sides and contact points.}
For~$k=2m\geqslant6$, the~even and odd supporting lines of~$P_{2m}(s)$ bound $P_m(s)$ and~$P_m(s+\uppi/m)$, respectively. Their points of~contact form two inscribed $m$-gons.

\begin{corollary}\label{cor:alternating-polygons}
For every~$s$,
\begin{align}
p_{[m],2m}(s)&=\frac{L(P_m(s))-L(P_m(s+\uppi/m))}{4m\tan(\uppi/m)},\label{eq:alt-perim}\\
Z_{m-1,2m}(s)&=\frac{G_m(s)-G_m(s+\uppi/m)}{2}.\label{eq:alt-inscribed}
\end{align}
Consequently, $\cP_{[m],2m}(\cO)=\{0\}$ if~and only if~the~two circumscribed polygons have equal perimeters for every~$s$, or equivalently, if~and only if
\begin{equation}\label{eq:alt-sides}
\sum_{j=0}^{m-1}\ell_{2j}(s)=\sum_{j=0}^{m-1}\ell_{2j+1}(s)
\qquad\text{for every }s.
\end{equation}
Moreover, $\cP_{[m-1],2m}(\cO)=\{0\}$ if~and only if~the~two inscribed polygons have the~same vertex centroid for every~$s$. Equivalently, the~two circumscribed polygons have the~same vertex centroid for every~$s$.
\end{corollary}

\begin{proof}
By~\eqref{eq:polygon-perimeter} and~\eqref{eq:cosine-projector-ordinary},
\begin{align*}
L(P_m(s))-L(P_m(s+\uppi/m))
&=2\tan\left(\frac{\uppi}{m}\right)\sum_{j=0}^{2m-1}(-1)^j h\left(s+\frac{\uppi j}{m}\right)\\
&=4m\tan\left(\frac{\uppi}{m}\right)p_{[m],2m}(s).
\end{align*}
This proves~\eqref{eq:alt-perim}. Condition~\eqref{eq:alt-sides} follows from Theorem~\ref{thm:polygon-closure} with~$r=m$. For a~fixed polygon one can also apply~\cite[Proposition~6.8\textup{(B)}]{ArnoldEtAl2017} after subtracting the~mean support number from each support number and hence the~mean side length from each side length.

For~$r=m-1$ and~$X=0$, the~rotations in~Theorem~\ref{thm:contact-centroid} alternate between the~identity and a~half-turn. This proves~\eqref{eq:alt-inscribed} and the~assertion about the~inscribed polygons.

By~\eqref{eq:two-centers}, if~$\Omega_m$ has period~$\uppi/m$, so does~$G_m$. Conversely, if~$G_m$ has period~$\uppi/m$, subtracting~\eqref{eq:two-centers} at~$s$ and~$s+\uppi/m$ gives a~homogeneous differential equation with solution
\begin{equation*}
\Omega_m(s)-\Omega_m\left(s+\frac{\uppi}{m}\right)=C\e^{2\ii s}.
\end{equation*}
The~left-hand side has period~$2\uppi/m$, so $C=0$ since~$m\geqslant3$.
\end{proof}

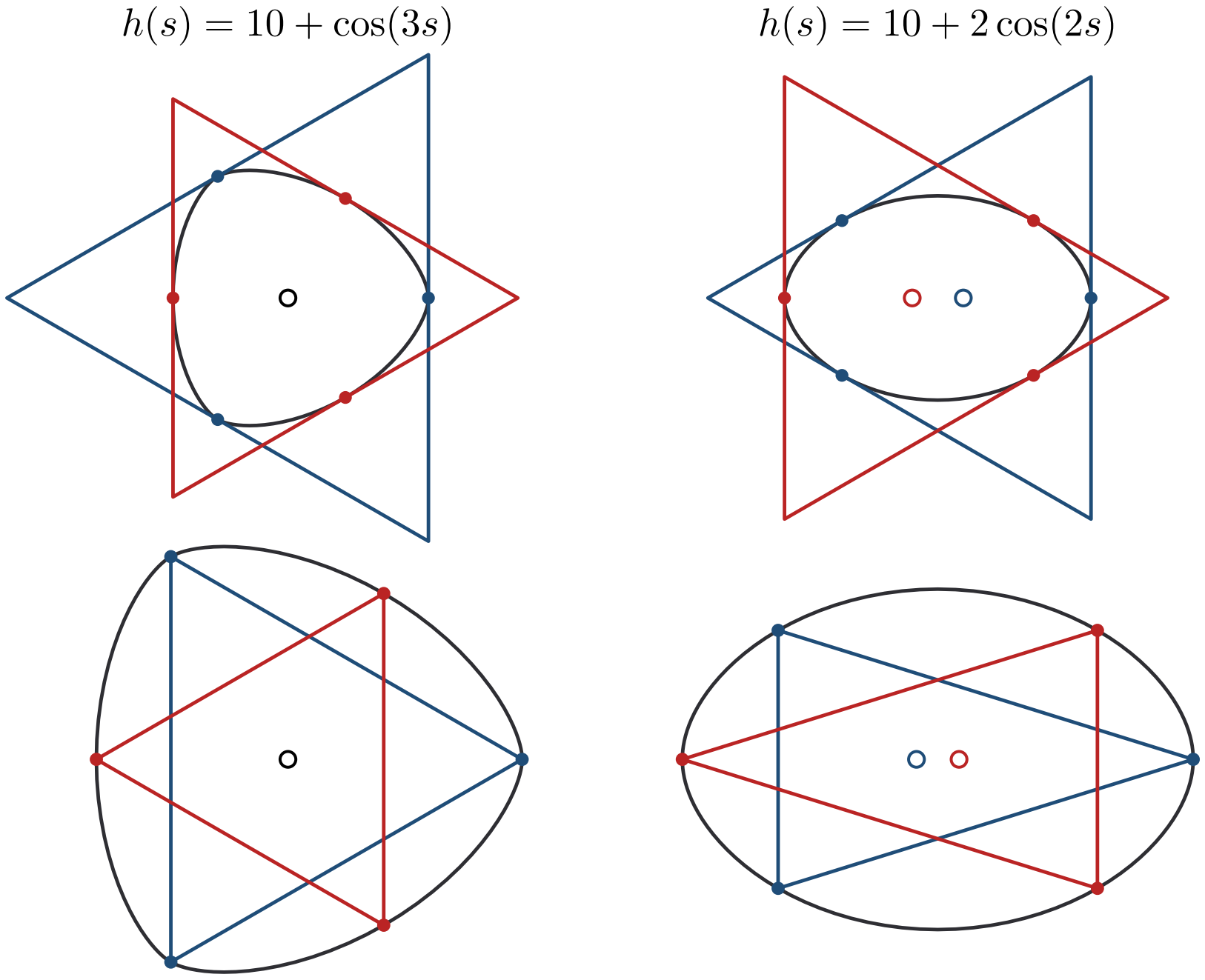
\begin{figure}[!htbp]
\centering
\begin{tikzpicture}[font=\small,line width=.9pt,line join=round,line cap=round]
\begin{scope}[shift={(0,0)}]
\node at (0,2.43) {$h(s)=10+\cos(3s)$};
\begin{scope}[x=0.114cm,y=0.114cm]
\draw[ovalink] plot[domain=0:360,samples=121,variable=\t] ({10*cos(\t)+2*cos(2*\t)-1*cos(4*\t)},{10*sin(\t)-2*sin(2*\t)-1*sin(4*\t)});
\draw[sideblue] (11,19.05256) -- (-22,0) -- (11,-19.05256) -- cycle;
\draw[gapred] (-9,15.58846) -- (-9,-15.58846) -- (18,0) -- cycle;
\filldraw[draw=sideblue,fill=sideblue,line width=.75pt] (11,0) circle[radius=1.25pt];
\filldraw[draw=gapred,fill=gapred,line width=.75pt] (4.5,7.79423) circle[radius=1.25pt];
\filldraw[draw=sideblue,fill=sideblue,line width=.75pt] (-5.5,9.52628) circle[radius=1.25pt];
\filldraw[draw=gapred,fill=gapred,line width=.75pt] (-9,0) circle[radius=1.25pt];
\filldraw[draw=sideblue,fill=sideblue,line width=.75pt] (-5.5,-9.52628) circle[radius=1.25pt];
\filldraw[draw=gapred,fill=gapred,line width=.75pt] (4.5,-7.79423) circle[radius=1.25pt];
\filldraw[draw=black,fill=white,line width=.75pt] (0,0) circle[radius=2pt];
\end{scope}
\end{scope}
\begin{scope}[shift={(0,-4.12)}]
\begin{scope}[x=.19cm,y=.19cm]
\draw[ovalink] plot[domain=0:360,samples=121,variable=\t] ({10*cos(\t)+2*cos(2*\t)-1*cos(4*\t)},{10*sin(\t)-2*sin(2*\t)-1*sin(4*\t)});
\draw[sideblue] (11,0) -- (-5.5,9.52628) -- (-5.5,-9.52628) -- cycle;
\filldraw[draw=sideblue,fill=sideblue,line width=.75pt] (11,0) circle[radius=1.3pt];
\filldraw[draw=sideblue,fill=sideblue,line width=.75pt] (-5.5,9.52628) circle[radius=1.3pt];
\filldraw[draw=sideblue,fill=sideblue,line width=.75pt] (-5.5,-9.52628) circle[radius=1.3pt];
\draw[gapred] (4.5,7.79423) -- (-9,0) -- (4.5,-7.79423) -- cycle;
\filldraw[draw=gapred,fill=gapred,line width=.75pt] (4.5,7.79423) circle[radius=1.3pt];
\filldraw[draw=gapred,fill=gapred,line width=.75pt] (-9,0) circle[radius=1.3pt];
\filldraw[draw=gapred,fill=gapred,line width=.75pt] (4.5,-7.79423) circle[radius=1.3pt];
\filldraw[draw=black,fill=white,line width=.75pt] (0,0) circle[radius=2pt];
\end{scope}
\end{scope}
\begin{scope}[shift={(5.8,0)}]
\node at (0,2.43) {$h(s)=10+2\cos(2s)$};
\begin{scope}[x=0.114cm,y=0.114cm]
\draw[ovalink] plot[domain=0:360,samples=121,variable=\t] ({10*cos(\t)+3*cos(1*\t)-1*cos(3*\t)},{10*sin(\t)-3*sin(1*\t)-1*sin(3*\t)});
\draw[sideblue] (12,17.32051) -- (-18,0) -- (12,-17.32051) -- cycle;
\draw[gapred] (-12,17.32051) -- (-12,-17.32051) -- (18,0) -- cycle;
\filldraw[draw=sideblue,fill=sideblue,line width=.75pt] (12,0) circle[radius=1.25pt];
\filldraw[draw=gapred,fill=gapred,line width=.75pt] (7.5,6.06218) circle[radius=1.25pt];
\filldraw[draw=sideblue,fill=sideblue,line width=.75pt] (-7.5,6.06218) circle[radius=1.25pt];
\filldraw[draw=gapred,fill=gapred,line width=.75pt] (-12,0) circle[radius=1.25pt];
\filldraw[draw=sideblue,fill=sideblue,line width=.75pt] (-7.5,-6.06218) circle[radius=1.25pt];
\filldraw[draw=gapred,fill=gapred,line width=.75pt] (7.5,-6.06218) circle[radius=1.25pt];
\filldraw[draw=sideblue,fill=white,line width=.75pt] (2,0) circle[radius=2pt];
\filldraw[draw=gapred,fill=white,line width=.75pt] (-2,0) circle[radius=2pt];
\end{scope}
\end{scope}
\begin{scope}[shift={(5.8,-4.12)}]
\begin{scope}[x=.19cm,y=.19cm]
\draw[ovalink] plot[domain=0:360,samples=121,variable=\t] ({10*cos(\t)+3*cos(1*\t)-1*cos(3*\t)},{10*sin(\t)-3*sin(1*\t)-1*sin(3*\t)});
\draw[sideblue] (12,0) -- (-7.5,6.06218) -- (-7.5,-6.06218) -- cycle;
\filldraw[draw=sideblue,fill=sideblue,line width=.75pt] (12,0) circle[radius=1.3pt];
\filldraw[draw=sideblue,fill=sideblue,line width=.75pt] (-7.5,6.06218) circle[radius=1.3pt];
\filldraw[draw=sideblue,fill=sideblue,line width=.75pt] (-7.5,-6.06218) circle[radius=1.3pt];
\filldraw[draw=sideblue,fill=white,line width=.75pt] (-1,0) circle[radius=2pt];
\draw[gapred] (7.5,6.06218) -- (-12,0) -- (7.5,-6.06218) -- cycle;
\filldraw[draw=gapred,fill=gapred,line width=.75pt] (7.5,6.06218) circle[radius=1.3pt];
\filldraw[draw=gapred,fill=gapred,line width=.75pt] (-12,0) circle[radius=1.3pt];
\filldraw[draw=gapred,fill=gapred,line width=.75pt] (7.5,-6.06218) circle[radius=1.3pt];
\filldraw[draw=gapred,fill=white,line width=.75pt] (1,0) circle[radius=2pt];
\end{scope}
\end{scope}
\end{tikzpicture}
\caption{Alternating sides of~$P_6(0)$ determine two circumscribed equilateral triangles (top). Their points of~contact form the~two inscribed triangles below, shown enlarged. White dots mark vertex centroids. On~the~left each pair has a~common centroid, but the~circumscribed triangles have different sizes. On~the~right the~circumscribed triangles are congruent, but their centers differ}
\label{fig:alternating-six}
\end{figure}

\begin{example}\label{ex:hexagonal-pair}
For~$k=6$, the~circumscribed triangles are equilateral. Thus $\cP_{[3],6}=\{0\}$ means that they are congruent for every~$s$, while $\cP_{[2],6}=\{0\}$ means that they are concentric for every~$s$ (see~Figure~\ref{fig:alternating-six}). In~the~first case the~inradii agree, and in~general their difference is $2p_{[3],6}(s)$ by~\eqref{eq:alt-perim}.

Grouping opposite sides in~$D_{2,6}(s)$ shows that concentricity in~every orientation is equivalent to
\begin{equation*}
\ell_0(s)+\ell_3(s)=\ell_1(s)+\ell_4(s)=\ell_2(s)+\ell_5(s)
\qquad\text{for every }s.
\end{equation*}
Indeed, a~real linear combination of~the~three cube roots of~unity vanishes precisely when all three coefficients agree.

Grouping opposite support numbers in~$(E_{2,6}h)(s)$ in~the~same way gives another equivalent condition. The~width function $s\mapsto h(s)+h(s+\uppi)$ must have period~$\uppi/3$, but it need not be constant.
\end{example}

\begin{remark}
More generally, let~$k=md$ with~$m\geqslant3$ and~$d\geqslant2$. The~supporting lines with indices $j,j+d,\ldots,j+(m-1)d$ bound the~polygon $P_m(s+2\uppi j/k)$. Grouping the~terms of~$(E_{ma,k}h)(s)$ by~their indices modulo~$d$ and using~\eqref{eq:polygon-perimeter} gives, for~$1\leqslant a<d$,
\begin{equation*}
\frac1d\sum_{j=0}^{d-1} L\left(P_m\left(s+\frac{2\uppi j}{k}\right)\right)\e^{-2\uppi\ii aj/d}
=2m\tan\left(\frac{\uppi}{m}\right)(E_{ma,k}h)(s).
\end{equation*}
By~Fourier inversion, the~$d$ perimeters agree for every~$s$ if~and only if~all $\cP_{[ma],k}$ with $1\leqslant a\leqslant\lfloor d/2\rfloor$ vanish. For~$m=2$, each pair of~opposite supporting lines determines a~width. The~same argument gives
\begin{equation*}
\frac1d\sum_{j=0}^{d-1}
\left(h\left(s+\frac{\uppi j}{d}\right)+h\left(s+\frac{\uppi j}{d}+\uppi\right)\right)
\e^{-2\uppi\ii aj/d}=2(E_{2a,2d}h)(s).
\end{equation*}
Thus the~same equivalence holds for the~$d$ widths.
\end{remark}
\FloatBarrier

\section{Isoperimetric decompositions for ovals}\label{sec:ordinary-isoperimetric}

\noindent
Each Preserving Set retains only harmonics of~order at~least two. By~\eqref{eq:normalized-area}, each such harmonic with a~nonzero coefficient contributes negatively to~the~oriented area.

\begin{proposition}\label{prop:ordinary-component-area}
For every hedgehog $\cH$ with support function~\eqref{eq:ordinary-Fourier},
\begin{equation}\label{eq:ordinary-component-area}
A_{\cP_{[r],k}}
=-\frac{\uppi}{2}
\sum_{\substack{n\geqslant2\\n\equiv\pm r\;(\mathrm{mod}\,k)}}
(n^2-1)(a_n^2+b_n^2)\leqslant0.
\end{equation}
Equality holds if~and only if~$\cP_{[r],k}=\{0\}$.
\end{proposition}

\begin{proof}
Apply~\eqref{eq:normalized-area} to~the~Fourier expansion~\eqref{eq:ordinary-filter}. Every coefficient $n^2-1$ is positive for~$n\geqslant2$.
\end{proof}
For an~individual Preserving Branch, define its oriented area by
\begin{equation*}
A_{\cZ_{r,k}}
=\frac12\int_0^{2\uppi}
\det\bigl(Z_{r,k}(s),Z_{r,k}'(s)\bigr)\dd s.
\end{equation*}
An~individual branch can have positive oriented area, as~we shall see in~Example~\ref{ex:ordinary-branch-pair}.

\begin{proposition}\label{prop:ordinary-branch-area}
With the~exponential Fourier coefficients $c_n$ as~in~Theorem~\ref{thm:ordinary-branch-filter},
\begin{equation}\label{eq:ordinary-branch-area}
A_{\cZ_{r,k}}
=\uppi\sum_{n\equiv r\;(\mathrm{mod}\,k)}
(n+1)(n-1)^2|c_n|^2.
\end{equation}
The~oriented areas satisfy
\begin{equation}\label{eq:ordinary-paired-branch-area}
A_{\cH_{\widehat h}}=\sum_{r\in\Z_k}A_{\cZ_{r,k}},
\qquad
A_{\cP_{[r],k}}=\sum_{t\in[r]}A_{\cZ_{t,k}}\leqslant0.
\end{equation}
\end{proposition}

\begin{proof}
For a~smooth closed planar curve $z(s)=\sum_m d_m\e^{\ii ms}$, Fourier orthogonality gives
\begin{equation*}
\frac12\int_0^{2\uppi}\det(z,z')\dd s
=\uppi\sum_m m|d_m|^2.
\end{equation*}
Formula~\eqref{eq:ordinary-branch-Fourier} has $m=n+1$ and~$d_m=(1-n)c_n$, which proves~\eqref{eq:ordinary-branch-area}. Distinct remainders give disjoint sets of~frequencies $n+1$, so all mixed terms vanish in~\eqref{eq:ordinary-branch-resolution} and~\eqref{eq:ordinary-realification2}. The~inequality follows from Proposition~\ref{prop:ordinary-component-area}.
\end{proof}

\begin{figure}[!htbp]
\centering
\includegraphics[width=0.98\textwidth]{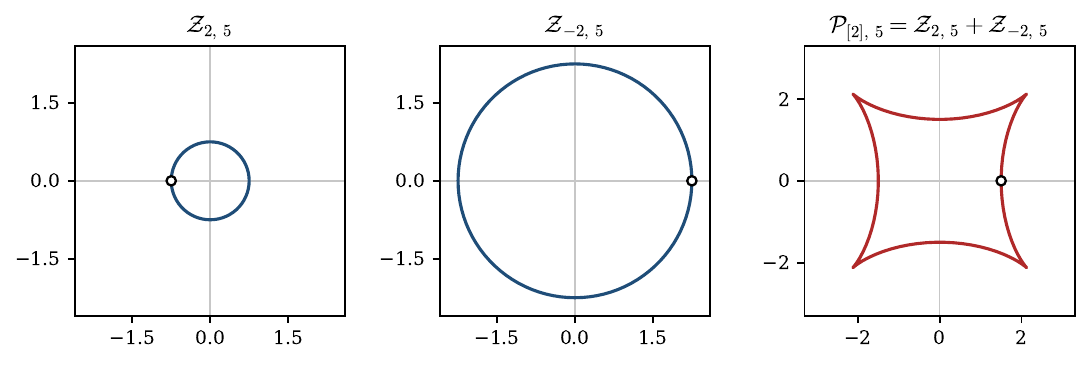}
\caption{The~Preserving Branches $\cZ_{2,5}$ and~$\cZ_{-2,5}$ from Example~\ref{ex:ordinary-branch-pair} and the~astroid obtained by~their pointwise sum. The~white marker indicates $s=0$ in~each panel}
\label{fig:ordinary-branch-pair}
\end{figure}

\begin{example}\label{ex:ordinary-branch-pair}
Let~$k=5$ and
\begin{equation*}
h(s)=20+\frac32\cos(2s).
\end{equation*}
Since $h+h''\geqslant31/2$, this is the~support function of~an~oval. The~second harmonic gives two oppositely oriented circles,
\begin{equation*}
Z_{2,5}(s)=-\frac34\e^{3\ii s},
\qquad
Z_{-2,5}(s)=\frac94\e^{-\ii s},
\end{equation*}
whose pointwise sum traces an~astroid (see~Figure~\ref{fig:ordinary-branch-pair}, see also~\cite[Proposition~4.1]{CufiReventos2016}),
\begin{equation*}
\cH_{p_{[2],5}}(s)=Z_{2,5}(s)+Z_{-2,5}(s).
\end{equation*}
Their oriented areas are
\begin{equation*}
A_{\cZ_{2,5}}=\frac{27\uppi}{16},
\qquad
A_{\cZ_{-2,5}}=-\frac{81\uppi}{16},
\qquad
A_{\cP_{[2],5}}=-\frac{27\uppi}{8},
\end{equation*}
respectively. The~positive contribution comes from the~smaller circle, traced three times counterclockwise. The~larger circle is traced once clockwise.
\end{example}
In~the~formula for~$\Delta_{\cO}$, the~two signed areas in~each pair must therefore be added before taking the~absolute value.

\begin{theorem}\label{thm:ordinary-master}
Let~$\cO$ be an~oval and let~$k\geqslant2$. Then
\begin{align}
\Delta_{\cO}
=4\uppi\sum_{[r]\in\mathfrak R_k}
\left|\sum_{t\in[r]}A_{\cZ_{t,k}(\cO)}\right|
=4\uppi\sum_{[r]\in\mathfrak R_k}
\left|A_{\cP_{[r],k}(\cO)}\right|.
\label{eq:ordinary-master}
\end{align}
\end{theorem}

\begin{proof}
By~\eqref{eq:isoperimetric-deficit}, $\Delta_{\cO}=-4\uppi A_{\cH_{\widehat h}}$. Grouping the~terms in~\eqref{eq:ordinary-paired-branch-area} by~sign orbit gives
\begin{equation*}
A_{\cH_{\widehat h}}
=\sum_{[r]\in\mathfrak R_k}\,\sum_{t\in[r]}A_{\cZ_{t,k}}
=\sum_{[r]\in\mathfrak R_k}A_{\cP_{[r],k}}.
\end{equation*}
Each inner sum is nonpositive, which proves both identities.
\end{proof}
For~$k=2$, the~scaling of~the~Constant Width Measure Set and the~double covering of~the~Wigner caustic yield the~isoperimetric identity~\cite{Zwierzynski2025}
\begin{equation*}
\Delta_{\cO}
=\uppi\left|A_{\mathrm{CWMS}(\cO)}\right|
+8\uppi\left|A_{\mathcal{E}_{1/2}(\cO)}\right|,
\end{equation*}
where the~Wigner caustic $\mathcal{E}_{1/2}(\cO)$ is counted once. Dropping the~first term recovers the~improved isoperimetric inequality of~\cite{Zwierzynski2016}, with equality precisely for ovals of~constant width.

In~normed planes, dos Santos and Craizer~\cite[Theorem~5.1]{dosSantosCraizer2022} obtained an~analogous identity by~projecting onto the~spaces of~centrally symmetric curves and curves of~constant width with zero dual length.
\begin{figure}[!htbp]
\centering
\includegraphics[width=\linewidth]{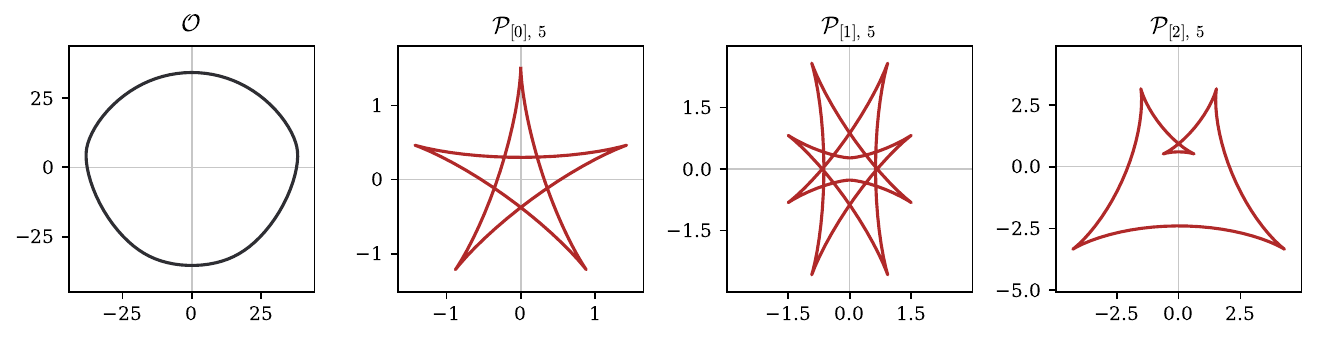}
\caption{The~oval $\cO$ defined by~\eqref{eq:k5-example-support} and its $(r,5)$-Preserving Sets for~$r=0,1,2$. Each curve is displayed at~its own natural scale}
\label{fig:ordinary-k5}
\end{figure}

\begin{example}\label{ex:ordinary-k5}
Consider the~oval with support function
\begin{equation}\label{eq:k5-example-support}
h(s)=36+\tfrac32\cos(2s)+\tfrac9{10}\sin(3s)
+\tfrac9{20}\cos(4s)+\tfrac3{10}\sin(5s)
+\tfrac9{50}\cos(6s).
\end{equation}
By direct calculations, we get that $h+h''\geqslant81/20>0$. The~three sign orbits are $[0]=\{0\}$, $[1]=\{1,4\}$, and~$[2]=\{2,3\}$. In~Figure~\ref{fig:ordinary-k5}, the~corresponding Preserving Sets come from the~fifth harmonic, the~fourth and sixth harmonics, and the~second and third harmonics, respectively. By~\eqref{eq:ordinary-component-area},
\begin{equation*}
\bigl(A_{\cP_{[0],5}},A_{\cP_{[1],5}},A_{\cP_{[2],5}}\bigr)
=-\frac{\uppi}{4000}\,(4320,8343,26460).
\end{equation*}
Hence $\Delta_{\cO}=39123\uppi^2/1000$ by~Theorem~\ref{thm:ordinary-master}.
\end{example}
\begin{corollary}\label{cor:ordinary-partial}
Let~$\cO$ be an~oval and let~$k\geqslant2$. For every proper subset $J\subsetneq\mathfrak R_k$,
\begin{equation}\label{eq:ordinary-partial}
\Delta_{\cO}
\geqslant4\uppi\sum_{[r]\in J}\left|A_{\cP_{[r],k}(\cO)}\right|.
\end{equation}
\nopagebreak
Equality holds if~and only if
\begin{equation}\label{eq:ordinary-partial-equality}
a_n=b_n=0
\quad\text{whenever } n\geqslant2\text{ and }[n]\notin J.
\end{equation}
\end{corollary}

\begin{proof}
Subtract the~terms indexed by~$J$ from the~exact sum~\eqref{eq:ordinary-master}. The~remainder is a~sum of~nonnegative quantities and vanishes exactly under~\eqref{eq:ordinary-partial-equality}.
\end{proof}

In~terms of~the~support functions, condition~\eqref{eq:ordinary-partial-equality} reads
\begin{equation*}
  \widehat h=\sum_{[r]\in J}p_{[r],k}.
\end{equation*}

\begin{remark}
For~$J=\varnothing$,~\eqref{eq:ordinary-partial} is the~classical isoperimetric inequality. For~\mbox{$k>2$} and~$J=\{[0]\}$, it gives the~first isoperimetric inequality for the~$k$th Order Preserving Set in~\cite{SafarewiczZwier2026}. The~areas of~the~other Preserving Sets account for the~entire difference between the~two sides.
\end{remark}

We now give a~geometric interpretation of~equality for every choice of~$J$ and two sharp estimates involving the~polygons of~Section~\ref{sec:polygons}.

\begin{corollary}\label{cor:polygonal-equality}
For~$k\geqslant3$, equality in~\eqref{eq:ordinary-partial} holds precisely when the~following conditions hold for every~$s$.
\begin{enumerate}[label=\textup{(\alph*)},leftmargin=2.2em]
\item If~$[0]\notin J$, then $L(P_k(s))=2ka_0\tan(\uppi/k)$.
\item If~$[1]\notin J$, then $G_k(s)=\Omega_k(s)$.
\item For every~$r\in\cR_k$ with $r\geqslant2$ and $[r]\notin J$, the~chain with turning angle~$2\uppi r/k$ closes.
\end{enumerate}
In~particular, for~$k\geqslant4$,
\begin{equation}\label{eq:regular-polygon-bound}
\Delta_{\cO}\geqslant4\uppi\left(\left|A_{\cP_{[0],k}}\right|+\left|A_{\cP_{[1],k}}\right|\right)
\end{equation}
with equality precisely when every equiangular $k$-gon circumscribed about~$\cO$ is regular. For~$k=2m\geqslant6$,
\begin{equation*}
\Delta_{\cO}\geqslant4\uppi\sum_{r=0}^{m-1}\left|A_{\cP_{[r],2m}}\right|
\end{equation*}
with equality precisely when the~two sums of~alternating side lengths agree for every~$s$.
\end{corollary}

\begin{proof}
Equality means that every omitted Preserving Set vanishes. Apply~\eqref{eq:polygon-perimeter}, Proposition~\ref{prop:two-centers} and Theorem~\ref{thm:polygon-closure}. The~two special cases follow from Table~\ref{tab:meissner} and Corollary~\ref{cor:alternating-polygons}.
\end{proof}

\medskip
\noindent\textit{The~area of~the~centroid curve.}
As~in~\cite[Lemma~4.8]{SafarewiczZwier2026}, we compute the~oriented area of~the~$k$th Order Midpoint Set over one interval of~length $2\uppi/k$,
\begin{equation*}
A_{\Omega_k}=\frac12\int_0^{2\uppi/k}\det(\Omega_k(s),\Omega_k'(s))\dd s.
\end{equation*}
The~next result improves the~coefficient of~$|A_{\Omega_k}|$ in~\cite[Theorem~5.2]{SafarewiczZwier2026} from~$2\uppi$ to~$2\uppi k(k-2)$.

\begin{theorem}\label{thm:centroid-sharp}
For~$k\geqslant3$,
\begin{align}
\left|A_{\cP_{[1],k}}\right|
&=k\left(\int_0^{2\uppi/k}|G_k(s)-\Omega_k(s)|^2\dd s-A_{\Omega_k}\right),\label{eq:centroid-energy}\\
\Delta_{\cO}&\geqslant 4\uppi\left|A_{\cP_{[0],k}}\right|
+2\uppi k(k-2)|A_{\Omega_k}|.\label{eq:centroid-sharp}
\end{align}
The~coefficient of~$|A_{\Omega_k}|$ is sharp. Equality in~\eqref{eq:centroid-sharp} holds if~and only if~each nonzero harmonic of~$h$ of~order $n\geqslant2$ satisfies $k\mid n$ or~$n=k-1$.
\end{theorem}

\begin{proof}
By~Corollary~\ref{cor:centroid-block} and~\eqref{eq:ordinary-branch-amplitude},
\begin{equation*}
\Omega_k(s)-S(\cO)=2\sum_{m\in k\Z\setminus\{0\}} c_{m-1}\e^{\ii ms}.
\end{equation*}
All sums over~$m$ in~this proof run over the~nonzero multiples of~$k$. Since $1$ and~$-1$ are distinct modulo~$k$, each real harmonic contributing to~$p_{[1],k}$ occurs exactly once in~this sum, with $|m-1|$ equal to~its order. As~$4|c_{m-1}|^2=a_{|m-1|}^2+b_{|m-1|}^2$, Proposition~\ref{prop:ordinary-component-area} gives
\begin{equation*}
\left|A_{\cP_{[1],k}}\right|=2\uppi\sum_m(m^2-2m)|c_{m-1}|^2.
\end{equation*}
On~the~other hand, by~\eqref{eq:two-centers} and Fourier orthogonality,
\begin{align*}
k\int_0^{2\uppi/k}|G_k(s)-\Omega_k(s)|^2\dd s
&=2\uppi\sum_m m^2|c_{m-1}|^2,\\
kA_{\Omega_k}&=4\uppi\sum_m m|c_{m-1}|^2.
\end{align*}
This proves~\eqref{eq:centroid-energy}. Since $m^2-2m\geqslant(k-2)|m|$ with equality only at~$m=k$ among the~indices in~the~sum, we obtain
\begin{equation*}
\left|A_{\cP_{[1],k}}\right|\geqslant\frac{k(k-2)}{2}|A_{\Omega_k}|.
\end{equation*}
Now apply~\eqref{eq:ordinary-master}. Equality requires all components with~$r\in\cR_k$, $r\geqslant2$, to~vanish and allows only the~frequency~$k$ in~$\Omega_k-S(\cO)$. These conditions are also sufficient. For $h(s)=a_0+\cos((k-1)s)$ with $a_0>(k-1)^2-1$, equality holds and $A_{\Omega_k}=\uppi$, proving sharpness.
\end{proof}

\medskip
\noindent\textit{The~mean polygonal deficit.}
For a~convex $k$-gon~$P$, write $\mathcal D_k(P)=L(P)^2-4k\tan(\uppi/k)A(P)$, where $A(P)$ is its enclosed area. For a~function of~the~normal angle, write $\langle f\rangle=(2\uppi)^{-1}\int_0^{2\uppi}f(s)\dd s$. The~remainder in~\eqref{eq:regular-polygon-bound} controls the~mean of~$\mathcal D_k(P_k(s))$ with a~sharp constant.

\begin{theorem}\label{thm:mean-poly}
For~$k\geqslant4$,
\begin{equation}\label{eq:sharp-poly}
\begin{aligned}
\Delta_{\cO}
\geqslant4\uppi\left(\left|A_{\cP_{[0],k}}\right|+\left|A_{\cP_{[1],k}}\right|\right)+\frac{3\uppi^2\cos^2(\uppi/k)}{k^2\sin(\uppi/k)\sin(3\uppi/k)}
\left\langle\mathcal D_k(P_k(s))\right\rangle.
\end{aligned}
\end{equation}
The~coefficient of~the~mean polygonal deficit is sharp. Equality holds if~and only if~every nonzero harmonic of~$h$ of~order $n\geqslant2$ satisfies $n=2$ or~$n\equiv0,\pm1\pmod k$.
\end{theorem}

\begin{proof}
The~signed triangle area formula, the~discrete Parseval identity and~\eqref{eq:side-transform} give
\begin{align*}
2A(P_k(s))&=\sum_{j=0}^{k-1}h\left(s+\frac{2\uppi j}{k}\right)\ell_j(s)\\
&=\frac{2k}{\sin(2\uppi/k)}\sum_{r\in\Z_k}
\bigl(\cos(2\uppi r/k)-\cos(2\uppi/k)\bigr)
\left|(E_{r,k}h)(s)\right|^2.
\end{align*}
The~terms at~$\pm1$ vanish. The~term at~$r=0$ cancels in~the~polygonal deficit because $L(P_k(s))=2k\tan(\uppi/k)(E_{0,k}h)(s)$. For~$2\leqslant r\leqslant\lfloor k/2\rfloor$, orthogonality gives
\begin{equation*}
\sum_{t\in[r]}\left\langle\left|E_{t,k}h\right|^2\right\rangle
=\left\langle p_{[r],k}^2\right\rangle.
\end{equation*}
Averaging over~$s$ and factoring the~difference of~cosines gives
\begin{multline}\label{eq:poly-mean}
\left\langle\mathcal D_k(P_k(s))\right\rangle
=\frac{4k^2}{\cos^2(\uppi/k)}
\sum_{r=2}^{\lfloor k/2\rfloor}
\sin\left(\frac{(r-1)\uppi}{k}\right)
\sin\left(\frac{(r+1)\uppi}{k}\right)
\left\langle p_{[r],k}^2\right\rangle.
\end{multline}
The~lowest possible harmonic order in~$p_{[r],k}$ is~$r$. Thus
\begin{equation*}
4\uppi\left|A_{\cP_{[r],k}}\right|
=4\uppi^2\left\langle (p_{[r],k}')^2-p_{[r],k}^2\right\rangle
\geqslant4\uppi^2(r^2-1)\left\langle p_{[r],k}^2\right\rangle.
\end{equation*}
Since $\sin(x)/x$ decreases strictly on~$(0,\uppi)$, we have
\begin{equation*}
\frac{\sin((r-1)\uppi/k)}{r-1}
\frac{\sin((r+1)\uppi/k)}{r+1}
\leqslant\frac{\sin(\uppi/k)\sin(3\uppi/k)}{3},
\end{equation*}
with equality only for~$r=2$. Combining these two estimates with~\eqref{eq:poly-mean} and~\eqref{eq:ordinary-master} gives~\eqref{eq:sharp-poly}. Equality allows only the~second harmonic among the~components with~$r\geqslant2$. The~oval $h(s)=a_0+\cos(2s)$ with~$a_0>3$ attains equality with positive mean polygonal deficit.
\end{proof}

\medskip
\noindent\textit{Equality and stability for partial sums.}
The~recurrence in~Proposition~\ref{prop:ordinary-recurrence} gives an~equivalent condition involving only translates of~$\widehat h$.

\begin{corollary}\label{cor:ordinary-functional-equality}
Equality in~\eqref{eq:ordinary-partial} holds if~and only if
\begin{equation*}
\left(\prod_{[r]\in J}
\left(T_k^2-2\cos\left(\frac{2\uppi r}{k}\right)T_k+I\right)\right)\widehat h=0,
\end{equation*}
where the~empty product is the~identity. For~$J=\{[r]\}$ this is~\eqref{eq:ordinary-recurrence} with~$p=\widehat h$. In~particular, $\widehat h\left(s+\frac{2\uppi}{k}\right)=\widehat h(s)$ for~$J=\{[0]\}$ and~$\widehat h\left(s+\frac{2\uppi}{k}\right)=-\widehat h(s)$ for~$J=\{[k/2]\}$ when~$k$ is even.
\end{corollary}

\begin{proof}
On~$\e^{\ii ns}$ the~factor indexed by~$[r]$ has eigenvalue \begin{equation*}
\bigl(\e^{2\uppi\ii n/k}-\e^{2\uppi\ii r/k}\bigr)\bigl(\e^{2\uppi\ii n/k}-\e^{-2\uppi\ii r/k}\bigr).
\end{equation*}
The~product therefore annihilates precisely the~harmonics with~$[n]\in J$. The~conclusion follows from~\eqref{eq:ordinary-partial-equality}.
\end{proof}

In~the~stability problem for the~generalized Chernoff inequality, Gao and Wang~\cite{GaoWang2012} estimated the~Hausdorff and $L^2$ distances to~the~Steiner disk (see also~\cite{Groemer1993} for a~survey of~stability in~convex geometry). Yang and Liu~\cite{YangLiu2022} obtained stability estimates for two related inequalities. Here we estimate the~$L^2$ distance from~$h$ to~the~subspace determined by~$J$. The~orthogonal projection $h_J$ need not be the~support function of~a~convex body.

\begin{theorem}\label{thm:ordinary-stability}
Let~$h$ be the~support function of~an~oval~$\cO$. For~$k\geqslant2$ and~$J\subsetneq\mathfrak R_k$, put
\begin{equation*}
h_J=a_0+a_1\cos(s)+b_1\sin(s)+\sum_{[r]\in J}p_{[r],k},
\qquad R_J=h-h_J,
\end{equation*}
and define
\begin{equation*}
\mu_J=\min\bigl\{n\geqslant2\colon [n]\notin J\bigr\}.
\end{equation*}
Then
\begin{align}
&\Delta_{\cO}
-4\uppi\sum_{[r]\in J}\left|A_{\cP_{[r],k}}\right|\notag\\
&\qquad=2\uppi\int_0^{2\uppi}\bigl(R_J'(s)^2-R_J(s)^2\bigr)\dd s\label{eq:ordinary-stability-exact}\\
&\qquad\geqslant2\uppi(\mu_J^2-1)\bigl\|R_J\bigr\|_{L^2(0,2\uppi)}^2.\label{eq:ordinary-stability-L2}
\end{align}
The~constant $2\uppi(\mu_J^2-1)$ is sharp.
\end{theorem}

\begin{proof}
The~omitted Fourier modes are exactly those of~$R_J$. Thus the~left-hand side of~\eqref{eq:ordinary-stability-exact} equals
\begin{equation*}
2\uppi^2\sum_{\substack{n\geqslant2\\{[n]\notin J}}}
(n^2-1)(a_n^2+b_n^2),
\end{equation*}
which by~Parseval's identity equals $2\uppi\int_0^{2\uppi}(R_J'^2-R_J^2)\dd s$. Replacing $n^2-1$ by~$\mu_J^2-1$ in~the~sum and applying Parseval's identity to~$R_J$ gives~\eqref{eq:ordinary-stability-L2}. A~single nonzero harmonic of~order $\mu_J$, together with a~sufficiently large circular term, gives equality and proves sharpness.
\end{proof}

For~$J=\varnothing$, $h_J$ is the~support function of~the~Steiner disk of~$\cO$, with center $S(\cO)$ and radius $L_{\cO}/(2\uppi)$. Since $\mu_J=2$, we recover Groemer's estimate~\cite[Theorem~4.3.1]{Groemer1996}
\begin{equation*}
\Delta_{\cO}\geqslant6\uppi\left\|\widehat h\right\|_{L^2(0,2\uppi)}^2.
\end{equation*}
Cuf\'{\i} and Revent\'os~\cite{CufiReventos2016} sharpened this bound using the~area enclosed by~the~pedal curve with respect to~the~Steiner point.

\FloatBarrier

\section*{Statements and Declarations}

\noindent\textbf{Funding.} The~authors received no financial support for the~research, authorship, or publication of this article.

\noindent\textbf{Competing interests.} The~authors declare that they have no competing interests.

\noindent\textbf{Data availability.} No datasets were generated or analysed in this theoretical study.

\noindent\textbf{Figures.} The~figures in this work were produced with Python and TikZ.

\noindent\textbf{Declaration of~generative AI and AI-assisted technologies\newline in~the~manuscript preparation process.} During the~preparation of this work, the~authors used OpenAI's ChatGPT to check mathematical statements, search the~literature, make TikZ figures, and edit the~text. After using this tool, the~authors reviewed and edited the~content as needed and take full responsibility for the~content of~the~published article.

\raggedbottom

\end{document}